\documentclass[11pt,reqno,oneside]{amsart}
\usepackage[T1]{fontenc}
\usepackage{iftex}
\ifPDFTeX\usepackage[utf8]{inputenc}\fi
\usepackage{amsmath,amssymb,mathtools}
\IfFileExists{newtxtext.sty}{%
  \IfFileExists{newtxmath.sty}{\usepackage{newtxtext,newtxmath}}{\usepackage{lmodern}}%
}{\usepackage{lmodern}}
\usepackage[letterpaper,textwidth=6.28in,textheight=9.03in,centering,headheight=14pt,headsep=16pt]{geometry}
\usepackage{microtype}
\usepackage{enumitem}
\usepackage{xcolor}
\definecolor{ink}{HTML}{164B64}
\usepackage[unicode,colorlinks=true,linkcolor=ink,citecolor=ink,urlcolor=ink,bookmarksnumbered=true]{hyperref}
\hypersetup{pdftitle={Endpoint pointwise convergence for the Schrodinger equation on standard tori},
 pdfsubject={Research preprint, 17 December 2026}}
\usepackage{bookmark}
\setlist[enumerate]{itemsep=3pt,topsep=5pt,leftmargin=2em}
\allowdisplaybreaks[1]
\numberwithin{equation}{section}
\newtheorem{theorem}{Theorem}[section]
\newtheorem{lemma}[theorem]{Lemma}
\newtheorem{prop}[theorem]{Proposition}
\newtheorem{cor}[theorem]{Corollary}
\newtheorem*{claim}{Claim}
\newcommand{\R}{\mathbb R}
\newcommand{\T}{\mathbb T}
\newcommand{\Z}{\mathbb Z}
\newcommand{\N}{\mathcal N}
\newcommand{\B}{\mathfrak B}
\newcommand{\A}{\mathcal A}
\newcommand{\Q}{\mathcal Q}
\newcommand{\cP}{\mathcal P}
\newcommand{\norm}[1]{\lVert#1\rVert}
\newcommand{\supp}{\operatorname{supp}}
\newcommand{\dist}{\operatorname{dist}}
\newcommand{\ind}{\mathbf 1}
\newcommand{\arx}[1]{\href{https://arxiv.org/abs/#1}{arXiv:#1}}
\newcommand{\Sect}[1]{Section~\ref{#1}}
\newcommand{\Lem}[1]{Lemma~\ref{#1}}
\newcommand{\Prop}[1]{Proposition~\ref{#1}}
\newcommand{\Thm}[1]{Theorem~\ref{#1}}
\DeclareMathOperator{\proj}{proj}

\title[Endpoint convergence on standard tori]{Endpoint pointwise convergence for the\\
Schr\"odinger equation on standard tori}

\author{Wenjuan Li, \hspace{0.2cm}Hongqiang Wang, \hspace{0.2cm}Huiju Wang}

\thanks{This work is supported by the National Key R\&D Program of China (No.2023YFA1010800); Natural Science Foundation of China (No.12301113; No.12271435).}


\begin{document}
\begin{abstract}
We prove almost everywhere convergence for the Schr\"odinger equation
on the standard torus $\T^d$ at the critical Sobolev regularity
$\beta=d/(d+2)$ in every dimension $d\ge2$. For $2\le q<2(d+2)/d$,
we bound the $L^q_x$ norm of the time supremum of the sum of the
absolute values of the dyadic evolutions by the $H^\beta$ norm of
the initial datum. All frequency pieces are evaluated at a common
time. The proof uses a discretized projection theorem to rule out
clustering of large values at short scales. Multilinear Kakeya
estimates locate the first possible scale of critical clustering.
Near that scale we obtain a power saving for the deviation of the
spatially averaged energy from its mean. A bilinear maximal estimate
then allows us to sum the dyadic pieces and obtain a representative
continuous in time at almost every spatial point.
\end{abstract}
\maketitle

\section{Introduction}

\subsection{The question}
For which $s$ does every $f\in H^s(\R^d)$ satisfy
\[
 \lim_{t\to0^+}e^{it\Delta}f(x)=f(x)
 \quad\text{for almost every }x\in\R^d?
\]
This is Carleson's pointwise convergence problem for the free
Schr\"odinger equation.
Carleson \cite{Carleson} proved convergence on the line at $s=1/4$.
In higher dimensions the Euclidean threshold is $d/(2(d+1))$.
Bourgain \cite{Bourgain} gave the lower bound. For regularity strictly
above this value, Du, Guth and Li \cite{DGL} in the plane and Du and
Zhang \cite{DZ} in dimensions $d\ge3$ proved the local maximal estimates
that yield convergence.

We consider the analogous question on the standard flat torus
$\T^d$, where $\T=\R/\Z$ carries Haar probability measure.
Write $e(t)=\exp(2\pi i t)$ and
$\widehat f(n)=\int_{\T^d}f(x)e(-n\cdot x)\,dx$.
For a trigonometric polynomial $f$ set
\[
 U_tf(x)=\sum_{n\in\Z^d}\widehat f(n)e(n\cdot x-t|n|^2),\qquad
 \norm f_{H^s}^2=\sum_{n\in\Z^d}(1+|n|^2)^s|\widehat f(n)|^2.
\]
With spatial coordinates $2\pi x$ and time $2\pi t$, this is the
standard flow on $(\R/2\pi\Z)^d$. Time has period one. We also use $U_t$ for the unitary
$L^2$ multiplier with these Fourier coefficients. This definition
alone gives an equivalence class in $x$ for each fixed $t$.
The choice of a common representative will be part of the result.
For the remainder of the paper we use the exponents
\begin{equation}\label{exponents}
 d\ge2,\qquad \beta=\frac d{d+2},\qquad p=\frac{2(d+2)}d,\qquad
 \beta p=2.
\end{equation}

\subsection{The periodic threshold}
The two strict ranges are known. Compaan, Luc\`a and Staffilani
\cite[Proposition~3.1]{CLS} established the $L^2_x$ maximal bound for
$s>\beta$, with $\beta$ as in \eqref{exponents}. To see where this exponent enters, suppose
$\supp\widehat f\subseteq\{|n|\le2N\}$. Bernstein's inequality in time
and periodic Strichartz estimates from decoupling \cite{BD} give
\[
 \Big\|\sup_{t\in\T}|U_tf|\Big\|_2
 \lesssim N^{2/p}\norm{U_tf}_{L^p(\T^{d+1})}
 \lesssim_\varepsilon N^{\beta+\varepsilon}\norm f_2 .
\]
The time frequencies extend to size $4N^2$. Any fixed excess of
regularity over $\beta$ absorbs the loss and permits dyadic summation.

On the lower-bound side, Eceizabarrena and Luc\`a
\cite[Theorem~1.1]{EL} constructed data with divergence on a set of
positive measure below $d/(2(d+1))$. Two 2026 preprints reach the
larger periodic threshold. Cen, Gao and Zhang
\cite[Theorem~1.1 and Proposition~2.1]{CGZ} use affine congruence
classes and alignment of phases at rational times. Fenves and Tan
\cite[Theorems~1.1--1.2 and Corollary~1.3]{FT} use complex multiplication
on abelian varieties. More precisely, the annular construction
in \cite[Proposition~2.1]{CGZ} gives an unbounded sequence of
scales $N$, not assumed dyadic, and trigonometric polynomials with $\norm f_2=1$, supported in frequency at
$N\le|n|\le 2N$, for which
\[
 \big|\{x\in\T^d:\sup_{t\in\T}|U_tf(x)|\ge c_d N^\beta\}\big|
 \ge c_d.
\]
For each $s<\beta$ the divergence theorems give a datum in $H^s$
for which recovery fails on a set of positive measure.
At $s=\beta$ the size $N^\beta$ is comparable to the Sobolev norm
of these examples. This lower bound is compatible with endpoint
boundedness.

Two issues remain at equality. Even in dimension two, the sharp
space--time $L^4$ estimate of Herr and Kwak \cite{HK} gives by the
argument above only
\[
 \Big\|\sup_{t\in\T}|U_tf|\Big\|_2
 \lesssim N^{1/2}(\log(2+N))^{1/4}\norm f_2
 \qquad (\supp\widehat f\subseteq\{|n|\le2N\}),
\]
as in \cite[Proposition~4.1]{CGZ}. The logarithm here is an upper-bound
loss. The cited lower bounds do not force it for the maximal function.
Even a lossless estimate on each annulus would yield by the triangle
inequality only a sum of the norms of the pieces. The endpoint
Sobolev norm requires a square sum. The results just cited leave
the periodic equality case undecided.

\subsection{Main results}
Let $P_j$ denote the Fourier projection onto $2^j\le |n|<2^{j+1}$,
$j\ge1$. The remaining frequencies $|n|<2$ contribute a finite sum.

\begin{theorem}\label{main}
For $2\le q<p$ and any finite collection of trigonometric polynomials
$f_j=P_jf_j$,
\begin{equation}\label{absolute}
 \left\|\sup_{t\in\T}\sum_{j\ge1}|U_t f_j|\right\|_{L^q(\T^d)}
 \lesssim_{d,q}
 \left(\sum_{j\ge1}2^{2j\beta}\norm{f_j}_2^2\right)^{1/2}.
\end{equation}
The map $f\mapsto (t\mapsto U_t f)$ therefore extends boundedly
from $H^\beta(\T^d)$ to $L^q(\T^d;C(\T))$. In particular, for
trigonometric polynomials one has the endpoint maximal estimate
\begin{equation}\label{Ltwo}
 \left\|\sup_{t\in\T}|U_t f|\right\|_{L^2(\T^d)}
 \lesssim_d \norm f_{H^\beta(\T^d)}.
\end{equation}
\end{theorem}

\begin{cor}\label{convergence}
For each $f\in H^\beta(\T^d)$, the functions
\[
 \sum_n e^{-\epsilon|n|^2}\widehat f(n)e(n\cdot x-t|n|^2)
\]
converge as $\epsilon\downarrow0$, uniformly in $t$ for almost every $x$.
The limit agrees with $U_tf$ in $L^2_x$ at each time and tends to
$f(x)$ as $t\to0$ for almost every $x$.
\end{cor}

The endpoint here is the Sobolev index $s=\beta$. The spatial
exponent $q=p$ is a separate question and is excluded from
\eqref{absolute}. In fact $q>p$ is impossible even at $t=0$.
A cube of integer frequencies of side comparable to $N$ inside one
annulus, with coefficients one, gives a polynomial of size
$\gtrsim N^d$ on a ball of radius $c_d/N$ about zero. Its $H^\beta$
norm is comparable to $N^{\beta+d/2}$. The resulting necessary
inequality $d(1/2-1/q)\le\beta$ is equivalent to $q\le p$.
We make no assertion for arbitrary rectangular tori or for limits
along arbitrary sharp Fourier truncations. The supremum in
\eqref{absolute} uses one time for all frequencies at a given point.
Allowing a different maximizing time for each summand would change
the estimate.

\subsection{Strategy of the proof}
Three difficulties arise at the endpoint. The loss in the critical
Strichartz estimate prevents a direct application of Bernstein's
inequality in time. A local $L^2$ argument introduces a second
difficulty. If a space--time cube of side $l$ contains about $l^{d/2}$
large values, its contribution to the Schur bound can be of order
one at each dyadic scale. Summing these contributions may cost a
logarithm. Finally, a uniform estimate for each annulus leaves the
problem of summing the annuli with a square sum of Sobolev norms.

To address the first two difficulties, we dilate space and time by
$(M,M^2)$ and sample the resulting function in unit cells. A graph
contains at most one sample over each spatial unit cube. Galilean
changes of variables can destroy this property, so \Prop{samples}
allows several time cells over the same spatial cell, at the cost of
a small power of the local density and a factor depending on the total
count. For graphs, \Prop{graph} gives an additional gain when many
samples lie in the same cubes. In \Sect{reduction} we use this gain
to bound products of evolutions at two different frequencies.
The common time in \eqref{absolute} is crucial for this step.

For the first estimate we take a supremum over a finite range of
frequencies. A piece of width $M/s$ gives samples at frequency $M/s$.
When the original samples occupy dense cubes of side $s^2$, the
density bound for the new samples improves. Take the exponents in
the supremum to be $\varepsilon$ and $\tau=\varepsilon^2$ with
$\varepsilon>0$ sufficiently small. For a configuration within a
factor of two of this supremum, we retain a set $P_1$ of at least
nine tenths of the samples satisfying
$\#(P_1\cap Q_l)\lesssim_{d,\varepsilon}l^{d+1-2/5}$ for every
dyadic cube of side $1\le l\le M$. We then remove
coefficients concentrated near affine hyperplanes.
Sections~\ref{packets}--\ref{strips} give these reductions.

In \Sect{geometry} we use two weights in the multilinear Kakeya
inequality \cite{Guth} for the same packet class. The first counts
incidences. At scales $R\to\infty$ with $\log R/\log M\to0$,
excessive clustering would force more occupied cubes than the
count profile allows, or else give small projections in many
directions. The latter alternative contradicts the discretized
projection theorem of He \cite{He}. Assuming the sample estimate
fails, \Sect{projection} thus obtains a uniform counting bound up
to $M^\delta$ for some fixed $\delta>0$ along one sequence of near
extremizers.

The second choice of weights measures the energy in a block.
It leads to the critical length
\[
 R_M=M^{4/(d+2)},\qquad R_M^{d/2}=M^{2\beta},\qquad R_M M^{2\beta}=M^2.
\]
In \Sect{first} we pass to a subset with $M^{\gamma(t)+o(1)}$
points in each occupied cube at side $M^t$, rounded down dyadically.
If $a_0$ is the first positive exponent with $\gamma(a_0)=da_0/2$,
the block energy bound at the end of a finite sequence of scales
forces the side $s_0\approx M^{a_0}$ to satisfy
$s_0^{d/2}\ge M^{2\beta-o(1)}$, or $s_0\ge R_M M^{-o(1)}$.
The identity $R_M M^{2\beta}=M^2$ converts the global energy factor
$M^{d+2-2\beta}/T$ at side $T$ into $M^d R_M/T$.

The remaining subpower loss cannot be absorbed into the desired
endpoint bound. In \Sect{energy} we use the distribution of the
remaining frequencies to show that spatially averaged energy is close
to its mean in space--time $L^1$, with a power saving. In
\Sect{finish} we use this saving near the critical length, first for
general samples and then for graphs.

We use paraboloid decoupling \cite{BD} to track packet multiplicity on the sampled
cubes without imposing compact support on the packets. Schur's test
suffices for the local restriction step up to counting exponent
$d/2$; above that exponent we use fractal restriction \cite{DZ}.
What links these estimates is the conversion of a large local
count into simultaneous incidence and energy constraints on one
packet class.

The folding step in \Sect{rescale} uses an exact period lattice,
which is not generally available on irrational rectangular tori.
Also, for $q>2$ the interpolation in \Sect{reduction} requires an
exponent strictly between $q$ and $p$ and so does not give $q=p$.

\subsection{Conventions}
Unless stated otherwise, frequency scales $M,N$ and counting
side lengths are dyadic and at least one. A real upper bound on a
side length refers to all dyadic sides up to that bound.
We use half-open standard dyadic cubes
in space--time. Write $z_Q$ for the center of $Q$ and
$Q_l(z)$ for the cube of side $l$ containing $z$.
A ball of comparable radius or a translate of a cube can be
covered by a bounded number of such cubes, cutting at periods as needed.

For nonnegative quantities $A,B$ we write $A\lesssim B$ or $B\gtrsim A$
if $A\le CB$ with a constant independent of the varying scales.
We write $A\approx B$ when both inequalities hold. Constants may
depend on the dimension and fixed smooth cutoffs. Subscripts indicate
additional dependence. The constants $C_d$ and $c_d$ may change
between estimates. Along a sequence $S\to\infty$, a positive factor
$S^{o(1)}$ has logarithm $o(\log S)$. Such a factor need not be
bounded. In upper estimates this notation allows losses bounded by
$C_\xi S^\xi$ for every fixed $\xi>0$. Errors in a uniform estimate
are uniform over the indicated family. An equality $A=S^{a+o(1)}$
for $A>0$ means $\log A/\log S\to a$. We use $S^{-o(1)}$ in lower
bounds to denote the reciprocal of an allowed loss. In particular,
if $\log s/\log M\to0$, a loss $M^{o(1)}$ need not be $s^{o(1)}$.

\section{Two counting estimates and the summation argument}\label{reduction}

Call a coefficient vector $a$ admissible at $M$ if $\supp a\subseteq
\{n\in\Z^d:|n|\le 2M\}$ and $\sum_n|a_n|^2\le1$. Put
\[
 u_a(x,t)=\sum_n a_ne(n\cdot x-t|n|^2),\qquad
 V_{M,a}=M^{-\beta}u_a,\qquad
 v_{M,a}(y,t)=V_{M,a}(y/M,t/M^2).
\]
Coefficient vectors are assumed admissible at their indicated scale
unless stated otherwise. We suppress the coefficient vector only
when its identity is clear or the estimate is uniform in it.
A sample set $P$ is a nonempty subset of
$\Omega_M=[0,M)^d\times[0,M^2)$ with at most one point per unit
space--time cube. A \emph{graph} has at most one point over each unit
spatial cube. Set
\begin{equation}\label{density}
 Z=\#P,\quad H=H_M(P)=\max_{1\le l\le M}\max_{Q_l}
 \frac{\#(P\cap Q_l)}{l^d},\quad
 D=D_M(P)=\max\{Z/M^d,M^d/Z\}.
\end{equation}
In \eqref{density}, $H$ measures the largest local density and $D$ measures the
departure of the total count from $M^d$. Both are at least one,
and $H=1$ for a graph. In what follows, $P$ is the reference set,
$Y$ is a test subset and $\widetilde Y$ denotes its periodic copies.
We use $\cP$ for a set retained after the reductions in
\Sect{projection} or \Sect{finish}.

\smallskip\noindent\emph{Scales.}
In the packet decomposition, $M$ is the original frequency and
$N=M/s$ is the frequency after rescaling. We count cubes of side
$s$ inside blocks of side $s^2$. The auxiliary scale $R$ in
\Sect{projection} serves as the base for the limiting count profile;
it is distinct from the critical length $R_M$ in \eqref{length}.
A putative first contact with the critical exponent defines $s_0$
in \Sect{first}, while $T$ is the last side at which we control
occupancy in \Sect{energy}.

\begin{prop}[Sample estimate]\label{samples}
For all $\varepsilon,\tau>0$, all admissible $a$ and all sample sets,
\begin{equation}\label{count}
 |v_{M,a}|\ge\lambda>0\ \text{on }P
 \quad\Longrightarrow\quad
 \lambda(Z/M^d)^{1/p}\lesssim_{d,\varepsilon,\tau} H^\varepsilon D^\tau .
\end{equation}
\end{prop}

\begin{prop}[Clustering on graphs]\label{graph}
There is $c=c(d)>0$ with the following property. Let $2\le r\le M$,
$L=\min\{r,M/r\}$, and let $P$ be a graph. If
\begin{equation}\label{graphhyp}
 |v_{M,a}|\ge L^{-c}\ \text{on }P,\qquad
 \#(P\cap Q_r)\ge r^{d-1}L^{-c}
 \quad\text{for every occupied }Q_r,
\end{equation}
then $Z\lesssim_d M^d L^{-c}$.
\end{prop}

\subsection{Order of proof}
We first derive \Thm{main} assuming both propositions. The proof
of \Prop{samples} in Sections~\ref{packets}--\ref{finish} uses
a supremum with a finite frequency cutoff. Its finiteness suffices
for all the estimates on rescaled samples in \Sect{rescale}.
The short-scale contradiction in \Sect{projection} and the
large-scale argument in Sections~\ref{first}--\ref{energy} give a
bound independent of the cutoff in \Sect{finish}. Only then do
we use \Prop{samples} to prove \Prop{graph}. Neither proof uses
the maximal estimate or the product estimate below.

\subsection{Ranking time intervals}
Partition the unit space--time torus into boxes with spatial side
$1/N$ and temporal length $1/N^2$. Over each spatial cube, rank the
$N^2$ time intervals by decreasing supremum of $|V_{N,a}|$ on the
corresponding box. Let $V_N^{[k]}(x)$ be the $k$th largest of
these suprema over the spatial cube containing $x$, $1\le k\le N^2$.

For $z>0$ suppose $|\{x:V_N^{[k]}(x)>z\}|=m>0$. Choose a witness in each of the
first $k$ boxes over each such cube. After dilation the points form a
sample set with $H\le k$, $Z/N^d=mk$ and $D\le k/m$. By \eqref{count},
\begin{equation}\label{rank}
 z m^{1/p+\tau}\lesssim k^{-1/p+\varepsilon+\tau}.
\end{equation}
Fix any $2<q'<p$ and choose the parameters so that
$1/p+\tau<1/q'$ and $\varepsilon+\tau<1/p$.
Fix this choice in terms of $d,q'$ alone. The distribution is
bounded by one and, by \eqref{rank}, by
\[
 \left(C_{d,q'} k^{-1/p+\varepsilon+\tau}/z\right)^{1/(1/p+\tau)}.
\]
The exponent of $z^{-1}$ is strictly larger than $q'$. Integrating
the smaller bound against $q'z^{q'-1}\,dz$ gives
\begin{equation}\label{ranknorm}
 \norm{V_N^{[k]}}_{q'}\lesssim_{d,q'} k^{-1/p+\varepsilon+\tau},
 \qquad \left\|\sup_t|V_{N,a}|\right\|_{q'}\lesssim_{d,q'}1.
\end{equation}

\begin{lemma}\label{joint}
For $2\le N<M$, $r=M/N$ and $L=\min\{N,r\}$, one has, uniformly
for arbitrary admissible coefficient vectors at the two scales,
\begin{equation}\label{jointineq}
 \int_{\T^d}\sup_t|V_N(x,t)V_M(x,t)|\,dx\lesssim_d L^{-\sigma}
\end{equation}
for some $\sigma=\sigma(d)>0$.
\end{lemma}

\begin{proof}
Decrease $c$ in \Prop{graph} to be less than one.
Let $k=\lceil L^{c/2}\rceil$ (ordinary integer rounding) and keep the first
$k$ boxes over each spatial $1/N$-cube, resolving ties in a fixed
order. Here $k\le N^2$ since $L\le N$. Denote their union by $E_k$.
Off $E_k$, the low frequency factor is bounded by $V_N^{[k]}$, so this part
contributes at most $C_{d,q'}k^{-1/p+\varepsilon+\tau}$ by Cauchy--Schwarz and \eqref{ranknorm}.

In each spatial $1/M$-cube admitting a point of $E_k$ with
$|V_M|\ge L^{-c}$, choose one such space--time point. Dilating by
$(M,M^2)$ gives a graph in at most $N^dkr=M^dk/r^{d-1}$ cubes of
side $r$. Indeed, each low frequency box becomes an $r$ by $\cdots$
by $r$ by $r^2$ box. Discarding cubes with fewer than
$r^{d-1}L^{-c}$ points costs at most $M^dkL^{-c}$ points.
If any points remain, whole $r$-cubes were retained, so
\eqref{graphhyp} holds on the remaining graph. By \Prop{graph}
its cardinality is at most $C_d M^dL^{-c}$.
The corresponding spatial cubes, including the discarded ones,
therefore have total measure at most $C_d L^{-c/2}$. On their union
apply H\"older and \eqref{ranknorm} to the two maximal functions.
Elsewhere the high frequency factor inside $E_k$ is at most $L^{-c}$.
Together with the estimate off $E_k$, this yields
\[
 \int_{\T^d}\sup_t|V_NV_M|\,dx
 \lesssim_{d,q'} k^{-1/p+\varepsilon+\tau}
       +L^{-(c/2)(1-2/q')}+L^{-c}.
\]
Fixing $q'=(2+p)/2$ proves \eqref{jointineq}.
\end{proof}

The dependence on $N$ in \eqref{jointineq} is necessary for the
admissible class. Fix $N$ and choose the constant mode, so that
$V_N=N^{-\beta}$. Given an upper frequency scale from
\cite[Proposition~2.1]{CGZ}, round it up to the next dyadic $M$,
leaving a dyadic scale unchanged. The polynomial there is admissible
at $M$, and rounding reduces the normalized level by at most
a factor $2^\beta$. Thus the left side of \eqref{jointineq} is
$\gtrsim_d N^{-\beta}$ along an unbounded sequence of $M$.
In particular, a bound tending to zero with $M/N$ alone is impossible.

\subsection{Summing frequencies}
Fix $2<q<q'<p$. For $j$ in any finite set $I$ of $n\ge1$ distinct
positive integers take $F_j=|V_{2^j,a^{(j)}}|$. We claim that
\begin{equation}\label{restricted}
 \left\|\sup_t\sum_{j\in I}F_j\right\|_q\lesssim_{d,q} n^{1/q},
\end{equation}
where $q'$ may be fixed in terms of $q,d$. By \Lem{joint}, the decay
for a pair $i<k$ stops improving once $k-i>i$. We therefore remove
a short initial segment before estimating the pairs. The indices
$j<C_0\log_2(2+n)$ contribute at most $C_{d,q}C_0\log(2+n)$ by
\eqref{ranknorm}. Keep the notation $I$ for the remaining indices,
but let $n$ continue to denote the original cardinality.

For nonnegative $u_j$, telescope the $q$th powers of the tail sums.
For each $i$, telescope again using the $(q-1)$st powers of partial
sums starting at $i$. This gives
\[
 \left(\sum_{j\in I}u_j\right)^q
 \le q\sum_{i\in I} u_i\left(\sum_{\substack{j\in I\\j\ge i}}u_j\right)^{q-1}
 \le q(q-1)\sum_{\substack{i,k\in I\\i\le k}}u_i u_k
            \left(\sum_{\substack{j\in I\\i\le j\le k}}u_j\right)^{q-2}.
\]
Take $u_j=F_j(x,t)$, take the time supremum, and integrate in $x$.
For a fixed pair $i\le k$, H\"older bounds the corresponding integral by
\[
 \Big\|\sup_t F_i F_k\Big\|_{q'/(q'-q+2)}
 \left(\sum_{\substack{j\in I\\i\le j\le k}}
            \Big\|\sup_t F_j\Big\|_{q'}\right)^{q-2}.
\]
Since $1<q'/(q'-q+2)<q'/2$, interpolate the $L^1$ bound
\eqref{jointineq} with the $L^{q'/2}$ bound from \eqref{ranknorm}.
For $i=k$ use \eqref{ranknorm} alone. The last display is at most
\[
 C_{d,q}\min(n,k-i+1)^{q-2}2^{-\sigma_1\min(i,k-i)}
\]
where $\sigma_1=\sigma(q'-q)/(q'-2)>0$. Indeed the identity
\[
 \frac{q'-q+2}{q'}=\frac{q'-q}{q'-2}
             +\frac{q-2}{q'-2}\frac2{q'}
\]
gives the interpolation weights. The terms with $k-i\le i$ have bounded sum
per $i$, since $\sum_{h\ge0}(h+1)^{q-2}2^{-\sigma_1h}<\infty$.
For $k-i>i$ the total is bounded by $C_{d,q}n^q(2+n)^{-\sigma_1 C_0}$.
Choosing $C_0>(q+1)/\sigma_1$ bounds the integral for the
remaining indices by $C_{d,q}n$. Taking the $q$th root and using
$\log(2+n)\lesssim_q n^{1/q}$ for the removed terms proves
\eqref{restricted}.

If $\sum b_j^2=1$ and $b_j\ge0$, the set where
$2^{-l-1}<b_j\le2^{-l}$ has at most $2^{2l+2}$ elements. Apply
\eqref{restricted} on each such set and sum
$\sum_{l\ge0}2^{-l+(2l+2)/q}<\infty$. This step requires $q>2$.
Normalizing the nonzero
$f_j$ separately and taking the $b_j$ proportional to
$2^{j\beta}\norm{f_j}_2$ proves \eqref{absolute} for $2<q<p$.
On the probability space $\T^d$ the bound with $q=(2+p)/2$ gives
the case $q=2$. Adding the finitely many low modes gives \eqref{Ltwo}.

\subsection{The representative}
Apply \eqref{absolute} to finite tails of the dyadic expansion of $f$.
For fixed $k$, monotone convergence in the upper summation limit gives
\[
 \left\|\sup_{t\in\T}\sum_{j\ge k}|U_tP_j f|\right\|_q
 \lesssim_{d,q}
 \left(\sum_{j\ge k}2^{2j\beta}\norm{P_jf}_2^2\right)^{1/2}
 \longrightarrow0 .
\]
Indeed, the supremum over finite upper limits commutes with the
supremum in time. For each finite sum the supremum in time can be taken on
a countable dense set. The nonnegative tails decrease in $k$, so
they also tend to zero almost everywhere. Off this one null set the
partial sums converge uniformly in time. The sum defines
a function $F\in L^q(\T^d;C(\T))$, after adding the low modes. Evaluation
at each $t$ agrees with $U_tf$ by $L^2$ uniqueness.
The regularizations in Corollary~\ref{convergence} are spatial heat convolutions
of $F$. The equality holds at every $(x,t)$ for each $\epsilon>0$ because
the heat convolution is jointly continuous, and evaluation at
each $t$ commutes with the spatial convolution. For a finite sum
convergence is uniform. For the tail the
supremum over heat parameters of the $C_t$ norm of the convolution
is bounded by a constant times the spatial Hardy--Littlewood maximal
function of the tail norm, by the periodic Gaussian kernel bound.
Consequently the $L^q_x$ norm of
$\limsup_{\epsilon\downarrow0}\|e^{\epsilon\Delta/(4\pi^2)}F-F\|_{C_t}$
is bounded by a constant times the $L^q_x(C_t)$ norm of every dyadic
tail. Letting the tail tend to zero gives uniform convergence in
$t$ off a single null set. The limit agrees with $f$ at time zero
almost everywhere, so continuity gives the required limit as $t\to0$.
This proves \Thm{main} and Corollary~\ref{convergence} subject to
Propositions~\ref{samples} and~\ref{graph}.

\section{Decoupling with packet multiplicities}\label{packets}

We give the version of refined decoupling used below. For related
estimates with weights and with lower dimensional localization see
\cite[Theorems~1.1 and~1.2]{DORZ} and \cite{Kim}. We include a proof
to specify the tails of the packets and the dependence on multiplicity.

\subsection{A continuous weight}
Temporarily let the spatial dimension be $n\ge1$, let
$r=2(n+2)/n$, and fix a sufficiently large $C_n$.
Consider a finite family at scale $s\ge1$,
\[
 F_T(x,t)=A_T e(x\cdot a_T-t|a_T|^2)\psi_T(u_T,v_T),\qquad
 u_T=\frac{x-2ta_T}{s}-\bar x_T,\qquad v_T=\frac{t}{s^2}-\bar t_T.
\]
The velocities satisfy $|a_T|\le C_n$. The profiles belong to a
bounded subset of the Schwartz class with Fourier support in a fixed
ball. Give the packets positive weights $\omega_T$. We assume two
bounds with a fixed constant $C$.
\begin{enumerate}[label=(\roman*)]
\item Each translate of a unit cube contains at most $C$ distinct
values of $sa_T$.
\item For a fixed $a_T$, the sum of $\omega_T$ over centers
$(\bar x_T,\bar t_T)$ in any unit cube is at most $C$.
\end{enumerate}
Fix $B_0>n+2$ and write
\[
 w_T=(1+|u_T|+|v_T|)^{-B_0},\qquad W=\sum_T\omega_T w_T,\qquad
 F=\sum_T\omega_T F_T.
\]

\begin{lemma}\label{weighted}
For every $\xi>0$,
\begin{equation}\label{cont}
 \int_{\R^{n+1}} |F|^r W^{1-r/2}
 \lesssim_{B_0,\xi} s^\xi s^{n+2}\sum_T\omega_T|A_T|^r .
\end{equation}
Constants here may also depend on the fixed bounds above.
\end{lemma}

\begin{proof}
Here $K$ denotes the reciprocal cap width. We use the following form of paraboloid decoupling
\cite[Theorem~1.1]{BD}. Suppose $\vartheta$ ranges over a grid of spatial
frequency cubes of side $1/K$ in a fixed bounded set. If
$\widehat G_\vartheta(\zeta,\omega)$ is supported where
$\dist(\zeta,\vartheta)\lesssim K^{-1}$ and
$|\omega+|\zeta|^2|\lesssim K^{-2}$, then
\begin{equation}\label{BD}
 \left\|\sum_\vartheta G_\vartheta\right\|_r
 \lesssim_\alpha K^\alpha\left(\sum_\vartheta\norm{G_\vartheta}_r^2\right)^{1/2}
 \qquad(\alpha>0).
\end{equation}
One takes thickness a sufficiently large fixed multiple of $K^{-2}$
and uses a fixed parabolic scaling and a time reflection. Each cap in
the theorem meets only boundedly many of the indicated supports,
and conversely. For sharp cap projections the vertical cutoff is
redundant on the support after this choice of thickness. Projection
onto the spatial cube is uniformly bounded on $L^r$ by the
one-dimensional interval multiplier theorem in each coordinate.

Let $C(s)$ be the optimal constant in \eqref{cont} with $s^\xi$
omitted. We omit empty families. By (i) and (ii), $W\lesssim s^n$.
H\"older gives $|F|^r\lesssim W^{r-1}\sum_T\omega_T w_T|A_T|^r$.
Multiplication by $W^{1-r/2}$ leaves $W^{r/2}$ times the last
sum. Since $\int w_T\lesssim_{B_0} s^{n+2}$, this proves finiteness
of $C(s)$ and a uniform bound for $1\le s<4$.

For $s\ge4$ put $K=2^{\lfloor(\log_2 s)/2\rfloor}$. Group the sums
$F_\vartheta,W_\vartheta$ according to $a_T\in\vartheta$. Tile space--time by
cubes $Q$ of side $K^2$. Since $K^2\le s$,
$W_\vartheta(z)\approx W_\vartheta(z_Q)$ on $Q$ and
\[
 W_\vartheta(z)\lesssim W_\vartheta(z_Q)(1+|z-z_Q|/K^2)^{B_0}.
\]
Choose $\chi_Q$ by scaling and translating a band-limited Schwartz
function of modulus at least one on the unit cube. Its Fourier support
lies in a ball of radius $C_n K^{-2}$ about zero. On the Fourier
support of a packet we have $|\zeta-a_T|\lesssim s^{-1}$ and
$|\omega+|\zeta|^2|\lesssim s^{-2}$. Hence $\chi_Q F_\vartheta$ satisfies the support
requirements in \eqref{BD}. Decoupling followed by H\"older gives
\begin{align*}
 \int_Q |F|^r W^{1-r/2}
 &\lesssim_\alpha K^{r\alpha}\left(\sum_\vartheta W_\vartheta(z_Q)\right)^{1-r/2}
        \left(\sum_\vartheta\norm{\chi_Q F_\vartheta}_r^2\right)^{r/2}\\
 &\le C_\alpha K^{r\alpha}
       \sum_\vartheta W_\vartheta(z_Q)^{1-r/2}\norm{\chi_Q F_\vartheta}_r^r .
\end{align*}
For the last step use convexity of $x^{r/2}$ with weights
proportional to $W_\vartheta(z_Q)$, omitting empty groups. Because
$1-r/2<0$, the comparison needed to sum over $Q$ is
\[
 W_\vartheta(z_Q)^{1-r/2}|\chi_Q(z)|^r
 \lesssim W_\vartheta(z)^{1-r/2}
       (1+|z-z_Q|/K^2)^{-n-2}.
\]
Indeed, the decay of $\chi_Q$ absorbs the power $B_0(r/2-1)$.
The last factor has bounded sum in $Q$, uniformly in $K,z$.
Summing in $Q$ yields the bound
$C_\alpha K^{r\alpha}\sum_\vartheta\int |F_\vartheta|^r W_\vartheta^{1-r/2}$.

For a cube with center $a$, remove the common modulation and change
variables to $x'=(x-2ta)/K$, $t'=t/K^2$. The new scale and velocities
are $s'=s/K$, $a'_T=K(a_T-a)$. The two packet coordinates are
unchanged, since
\[
 (x'-2t'a'_T)/s'=(x-2ta_T)/s,\qquad t'/(s')^2=t/s^2 .
\]
The family of profiles is unchanged as well. In particular the local
cutoffs $\chi_Q$ have disappeared before rescaling. The numbers
$s'a'_T$ are a common translate of $sa_T$ and the center condition
is preserved. The Jacobian $K^{n+2}$ gives
$C(s)\le C_\alpha K^{r\alpha}C(s/K)$. The product of the successive
$K$'s is at most $s$ and the number of iterations is at most $C\log\log(4s)$.
The accumulated constants grow at most like
$(\log(4s))^{C_{n,B_0,\alpha}}$. Taking $r\alpha<\xi/2$ proves the lemma.
\end{proof}

\subsection{A frequency slab and discrete samples}
Return to $n=d$ and $\omega_T=1$. Define
\[
 p_*=\frac{2(d+1)}{d-1},\qquad 1-\frac{p}{p_*}=\frac{2}{d(d+1)}>0.
\]
For an affine hyperplane $E$ in frequency space let $E_u$ denote
its closed $u$-neighborhood.

\begin{lemma}\label{slice}
If the $a_T$ lie in $E_{C/s}$, then \eqref{cont} holds with $r=p_*$
and the same volume factor $s^{d+2}$.
\end{lemma}

\begin{proof}
Let $a$ be the point of $E$ nearest the origin. It is bounded
whenever the family is nonempty. Remove the phase
$e(x\cdot a-t|a|^2)$ and set $x'=O(x-2ta)$, where $O$ is orthogonal
and sends $E-a$ to $\R^{d-1}\times\{0\}$. Indeed,
\[
 x\cdot(a_T-a)-t(|a_T|^2-|a|^2)
 = x'\cdot O(a_T-a)-t|a_T-a|^2 .
\]
The new velocity and spatial center are $O(a_T-a)$ and $O\bar x_T$.
The packet coordinates become $(Ou_T,v_T)$, so the profiles undergo
only a rotation, the weights are unchanged, and the Jacobian is one.
The scaled velocities undergo a common translation and rotation.
For each velocity the centers undergo a rotation in space. The inverse
image of a unit cube in either condition is covered by boundedly many
unit cubes, which preserves (i) and (ii) up to fixed factors.

Relabel the variables and write $a_T=(a'_T,a_{T,d})$, where
$|a_{T,d}|\lesssim1/s$. Fix $x_d$ and put
\[
 h_T=x_d/s-\bar x_{T,d}-2sa_{T,d}\bar t_T,\qquad
 \omega'_T=(1+|h_T|)^{-B_0}.
\]
The last spatial profile coordinate is $h_T-2sa_{T,d}v_T$.
Absorb the normal modulation into the sliced profile, and divide
that profile by $\omega'_T$. The resulting profile in $(u'_T,v_T)$
is uniformly Schwartz. Indeed
$|h_T|\le |h_T-2sa_{T,d}v_T|+C|v_T|$, and all slopes are bounded.
Its Fourier support is uniformly bounded by restriction to this
affine slice and the bounded time frequency $-s^2a_{T,d}^2$ in the
$v_T$ coordinate. Thus the sliced sum has coefficients $A_T$ and
weights $\omega'_T$.

Each unit cube of projected scaled velocities comes from boundedly
many velocities by the slab condition. For one such full velocity,
fix a unit cube of $(\bar x'_T,\bar t_T)$. In it $2sa_{T,d}\bar t_T$
varies by at most a fixed constant. Thus the sum of $\omega'_T$
is bounded by a constant times a translate of
$\sum_{j\in\Z}(1+|j|)^{-B_0}$, by grouping $\bar x_{T,d}$ into unit
intervals and applying (ii) before projection. This proves (ii)
after projection uniformly in the slice. The weight in dimension $d-1$ obeys
\[
 W'=\sum_T\omega'_T(1+|u'_T|+|v_T|)^{-B_0}\lesssim W
\]
because the product $(1+|h_T|)(1+|u'_T|+|v_T|)$ controls
$1+|u_T|+|v_T|$. As $1-p_*/2<0$, \Lem{weighted} in dimension $d-1$
bounds the desired integral on the slice. Finish by integrating
$\omega'_T$ in $x_d$, using $\int_\R\omega'_T\,dx_d\approx s$.
\end{proof}

Fix $0<\eta<1$. A packet $T$ is \emph{adjacent} to an $s$-cube $Q$ if
$|u_T(z_Q)|+|v_T(z_Q)|\le C_d' s^\eta$, where $C_d'$ is a sufficiently
large fixed constant. In this definition the scale of the packets
is also $s$.

Here $F$ is the sum of a finite family of packets with unit weights.
In \Sect{rescale} we estimate the tails of the infinite expansion
before applying the following lemma to finite subfamilies.

\begin{lemma}\label{discrete}
Let $Y$ have at most one point per unit space--time cube. Suppose
at most $J_0\ge1$ packets are adjacent to each occupied $s$-cube. Then
\begin{equation}\label{discreteineq}
 \sum_{z\in Y}|F(z)|^p\lesssim_{\eta,\xi}
 s^\xi J_0^{p/2-1}s^{d+2}\sum_T |A_T|^p.
\end{equation}
If the velocities are in $E_{C/s}$, the $|A_T|$ are comparable
within a factor of two, and each $s$-cube has at most
$C_Y s^{d+1-\kappa}$ points, the right side can be multiplied by
$(C_Ys^{-\kappa})^{1-p/p_*}$.
\end{lemma}

\begin{proof}
For $r=p$ or $p_*$ the relevant continuous estimate also holds
with the integral replaced by a sum over $Y$. Indeed, convolve $F$
with a fixed Schwartz kernel reproducing its bounded Fourier
support. Jensen's inequality and
$W(z')/W(z)\lesssim(1+|z-z'|)^{B_0}$ give
\[
 |F(z)|^r W(z)^{1-r/2}\lesssim
 \int (1+|z-z'|)^{-d-2}|F(z')|^r W(z')^{1-r/2}\,dz'.
\]
The sum of the kernel over $z\in Y$ is uniformly bounded. At a
point of $Y$ the nonadjacent
weights contribute at most $C_{B_0,d}s^{d-\eta(B_0-d-1)}$, by (i) and
(ii). Choose $B_0$ large in terms of $\eta,d$. Then $W\lesssim J_0$
on $Y$, proving \eqref{discreteineq}.

A unit cube in the coordinates $(u_T,v_T)$ meets, in physical space,
at most $C_ds$ cubes of side $s$. Summation with the weight gives
$\sum_Y w_T\lesssim C_Ys^{d+2-\kappa}$. H\"older gives
\[
 \sum_Y |F|^p \le
 (\sup_Y W)^{p/2-1}
 \left(\sum_Y |F|^{p_*} W^{1-p_*/2}\right)^{p/p_*}
 \left(\sum_Y W\right)^{1-p/p_*}.
\]
The power of $W$ inside the two H\"older factors totals
$1-p/2$. Use \Lem{slice} in its discrete form. The remaining
amplitude factor satisfies
\[
 \left(\sum_T|A_T|^{p_*}\right)^{p/p_*}
 \left(\#\{T\}\right)^{1-p/p_*}\lesssim\sum_T|A_T|^p
\]
by comparability. This gives the gain claimed in the lemma.
\end{proof}

\subsection{An estimate on a full period}
For any sample set $P$ the estimate \eqref{BD} implies
\begin{equation}\label{moment}
 \int_{\Omega_M}|v_{M,a}|^p+
 \sum_{z\in P}|v_{M,a}(z)|^p
 \lesssim_\xi M^{d+\xi}\norm a_2^p\qquad(\xi>0).
\end{equation}
Indeed, localize $u_a(y/M,t/M^2)$ by a smooth band-limited
Schwartz cutoff at scale $M^2$ majorizing one in modulus on
$[0,M^2]^{d+1}$. Each $1/M$ frequency cube meets only boundedly
many summands. Taking $K=M$ in \eqref{BD} gives the bound
$C_\alpha M^{\alpha+2(d+1)/p}\norm a_2$ in $L^p$. The cube
contains $M^d$ full periods. Divide the $p$th power by $M^d$ and
use $\beta p=2$, taking $\alpha=\xi/p$. The discrete estimate
follows by the same reproducing-kernel argument as above. Periodize
the decaying kernel and integrate over $\Omega_M$ once. The copies
of $P$ still have at most one point per unit cube, so the summed
kernel has a uniform bound. Equivalently, the continuous estimate
in the original variables is
\begin{equation}\label{unitmoment}
 \norm{u_a}_{L^p(\T^{d+1})}\lesssim_\xi M^\xi\norm a_2
 \quad(\xi>0).
\end{equation}
Here the change of variables contributes $M^{d+2}$ to the integral
and $M^{-\beta p}=M^{-2}$ comes from the normalization.

\section{Rescaling the samples}\label{rescale}

\subsection{A finite supremum}
For fixed small $\varepsilon,\tau>0$ and a finite dyadic cutoff $M_0$,
define $\B=\B_{\varepsilon,\tau}(M_0)$ to be the supremum of
\begin{equation}\label{quotient}
 \lambda (Z/M^d)^{1/p}H^{-\varepsilon}D^{-\tau}
\end{equation}
over all $M\le M_0$, admissible $a$, sample sets $P$ and $\lambda>0$
with $|v_{M,a}|\ge\lambda$ on $P$. This is finite by Cauchy--Schwarz.
For a given configuration we measure its distance from the supremum
by the ratio
\begin{equation}\label{cost}
 \mathcal E=\frac{\B H^\varepsilon D^\tau}{\lambda(Z/M^d)^{1/p}}\ge1 .
\end{equation}
In particular, for every $N\le M_0$, every vector $b$ admissible
at $N$ and every sample set $P'$ at $N$ on which $|v_{N,b}|\ge\mu>0$,
\[
 \mu\left(\frac{\#P'}{N^d}\right)^{1/p}
 \le \B_{\varepsilon,\tau}(M_0)\,H_N(P')^\varepsilon D_N(P')^\tau .
\]
This follows directly from \eqref{quotient}. At the rescaled
frequency we use precisely the cutoff and exponents in \eqref{cost}.
No uniform bound in $M_0$ is needed for this comparison.

Call the configuration near extremal when $\mathcal E\le2$. Along a sequence
of near extremizers with $\B\to\infty$ and \emph{fixed} positive parameters,
\begin{equation}\label{near}
 M\to\infty,\quad Z=M^{d+o(1)},\qquad
 H,D,\lambda,\B=M^{o(1)} .
\end{equation}
Indeed, bounded $M$ would bound the quotient by Cauchy--Schwarz.
For unbounded $M$ near extremality and \eqref{moment} give
\[
 \tfrac12\B H^\varepsilon D^\tau
 \le\lambda(Z/M^d)^{1/p}\le M^{o(1)}.
\]
Since $\B\to\infty$ and $H,D\ge1$, the fixed positive exponents
force $\log H,\log D=o(\log M)$. Now $D^{-1}\le Z/M^d\le D$,
which gives both bounds on $\lambda$. None of these conclusions
about $H,D$ is used with exponents tending to zero. We will also use \eqref{cost} for
configurations far from a maximizer. In all applications to a
different vector of coefficients, $\mathcal E$, $\lambda$, $Z$ and $H$ remain
those of the original configuration. The first use of the short-scale
argument will have $\mathcal E\le2$. Only after \eqref{count} has been proved
will we use that $\B$ is uniformly bounded in $M_0$ for fixed
$\varepsilon,\tau$.

\subsection{Exact expansion}
Take another admissible vector $g$ at $M$, put $w=v_{M,g}/\lambda$,
and fix $2\le s\le M$. Write
\[
 N=M/s,\qquad \widetilde M=\max(M,s^2),\qquad
 \widetilde\Omega=[0,\widetilde M)^d\times[0,M^2).
\]
Write $\ell_s=\widetilde M/M$. Extend the samples by spatial
periodicity to $\widetilde\Omega$, giving $\ell_s^d$ copies in all.
Tile $\widetilde\Omega$ by blocks $B$ of side $s^2$, subdivided into
cubes $Q$ of side $s$. If $s^2\ge M$, a block fills the extended
spatial domain.

Partition $\zeta=n/M$ into cubes $\mathcal C$ of side $c_d/s$ for a small
fixed dyadic $c_d$. Write $e_{\mathcal C}=\sum_{n/M\in {\mathcal C}}|g_n|^2$.
In each nonzero piece choose $\zeta_{\mathcal C}=n_{\mathcal C}/M\in {\mathcal C}$ with $g_{n_{\mathcal C}}\ne0$.
The choice ensures $|n-n_{\mathcal C}|\le2N$ on that piece. Put
\[
 \Psi_{\mathcal C}(y,t)=\left(\frac{y-2t\zeta_{\mathcal C}}{s},\frac{t}{s^2}\right),\qquad
 G_{\mathcal C}(\Psi_{\mathcal C}(y,t))=s^{d/2}e(-y\cdot\zeta_{\mathcal C}+t|\zeta_{\mathcal C}|^2) w_{\mathcal C}(y,t),
\]
where $w_{\mathcal C}$ is the corresponding part of $w$. The frequencies of $G_{\mathcal C}$
are $(s(\zeta-\zeta_{\mathcal C}),-s^2|\zeta-\zeta_{\mathcal C}|^2)$, in a fixed box.
Choose an integer $D_0$ so that this box is compactly inside
$(-D_0/2,D_0/2)^{d+1}$. Choose $\widehat\psi$ smooth with compact
support in the latter cube and equal to $D_0^{-(d+1)}$ on the box.
Poisson summation on each exponential gives, with $T=({\mathcal C},j)$,
\begin{align}
 w_{\mathcal C}(y,t)&=\sum_{j\in\Z^{d+1}} F_T(y,t),\qquad c_T=G_{\mathcal C}(j/D_0),
 \label{packetexp}\\
 F_T(y,t)&=s^{-d/2}c_T e(y\cdot\zeta_{\mathcal C}-t|\zeta_{\mathcal C}|^2)
                  \psi(\Psi_{\mathcal C}(y,t)-j/D_0).\notag
\end{align}
Indeed, for a frequency $\xi$ in the indicated box the sampling
sum has frequencies $\xi+D_0 m$, $m\in\Z^{d+1}$, with coefficients
$D_0^{d+1}\widehat\psi(\xi+D_0m)$. Only $m=0$ survives, with
coefficient one. The expansion converges absolutely at each point.
For each block the hypotheses in \Sect{packets} hold on every
finite sublist, with constants independent of the block.
A unit cube in $s\zeta$ meets only boundedly many of the frequency
cubes after scaling, and for each $\zeta_{\mathcal C}$ the centers $j/D_0$
have bounded multiplicity in unit cubes. The amplitude is $s^{-d/2}c_T$. In particular $s^{d+2}|s^{-d/2}c_T|^p=|c_T|^p$.
For $(g^{\mathcal C})_m=g_{n_{\mathcal C}+m}/\sqrt{e_{\mathcal C}}$ on the translated piece, zero
elsewhere, we have
\begin{equation}\label{transfer}
 c_T=s^{d/p}\sqrt{e_{\mathcal C}}\,v_{N,g^{\mathcal C}}(j/D_0)/\lambda ,
 \qquad \norm{g^{\mathcal C}}_2=1 .
\end{equation}
Here $d/2-\beta=d/p$. The map $\Psi_{\mathcal C}^{-1}$ sends the period generators
$(Ne_i,0)$ and $(0,N^2)$ to $(Me_i,0)$ and $(2Mn_{\mathcal C},M^2)$.
These generate the full original period lattice. This use of an
integer representative is important in the counting below.

Given a subset of the samples, in each block list the packets
adjacent to at least one occupied $Q$. Count a packet separately in
each block in which it is listed. For a fixed $\mathcal C$ the number adjacent
to a given $Q$ is $\lesssim s^{(d+1)\eta}$. The image $\Psi_{\mathcal C}(B)$
has spatial diameter at most $C_ds$ and time extent one. Thus each $B$ lists
at most $C_ds^{d+C_d\eta}$ packets per $\mathcal C$. Within a block a packet
is adjacent to at most $C_ds^{1+C_d\eta}$ cubes, by counting the $s$
time layers and the transverse displacement allowed in each layer.
All these bounds also apply to subfamilies of the lists.

\subsection{Density after reduction modulo the periods}
We call the reduction of the sampling positions modulo the spatial
period $N$ and the time period $N^2$ \emph{folding}. We retain
multiplicities when distinct entries of a list have the same image.
Assume $s^2\le M$ and work in blocks containing at least $A$
points of the original $P$, with $1\le A\le s^{2d+2}$.
We may take $A=1$. Only the original count, before restriction
to a subset, enters $A$.

\begin{lemma}\label{fold}
For fixed $\mathcal C$, reduce the listed sampling positions $j/D_0$ modulo
the periods $N,N^2$. The resulting multiset can be partitioned into
$C_ds^{C_d\eta}$ sample sets at $N$. Every nonempty subset $P'$
of one of them satisfies
\begin{equation}\label{foldineq}
 H_N(P')\lesssim s^{C_d\eta} H\, s^{2d+1}/A .
\end{equation}
The same conclusions hold, with fixed changes of constants, if all
sampling positions are first translated by the same vector, with
the block labels inherited from the untranslated list.
\end{lemma}

\begin{proof}
The inverse image of a listed center is within $C_ds^{2+\eta}$ of
its block. It can therefore be listed by at most $C_ds^{C_d\eta}$ blocks.
All inverse centers lie in the corresponding enlargement of
$\Omega_M$. The period identity after \eqref{transfer} shows that
each folded position has at most $C_ds^{C_d\eta}$ possible lifts in this
enlargement. Indeed $s^{2+\eta}/M\le s^\eta$, and the original
period lattice is rectangular even though the transformed time
generator has a spatial component. The fixed sampling lattice has boundedly many distinct
folded positions per unit cube. Coloring by rank in each unit cube
gives the asserted partition.

There is nothing to prove if the list is empty. Otherwise an
eligible block exists, so $A\le Hs^{2d}$. For $1\le l\le s$ the
unit count bounds the density by $l\le s\le Hs^{2d+1}/A$.
For $s\le l\le N$ pull back
a cube of side $l$ under $\Psi_{\mathcal C}$. The resulting region has temporal
length $s^2l$ and spatial width $sl$, moving with velocity $2\zeta_{\mathcal C}$.
After projection modulo the original periods, its $C_ds^{2+\eta}$
neighborhood contains all the full blocks contributing to that cube.
Divide the time interval into $s$ pieces of length $sl$. The spatial
displacement on each piece is at most $C_dsl$, and $s^{2+\eta}\le sl\,s^\eta$.
Thus $C_ds^{1+C_d\eta}$ cubes of side $sl$ suffice, including boundary
splits. Since $sl\le M$, disjointness of the blocks bounds their
number by $C_ds^{1+C_d\eta}H(sl)^d/A$. Multiply by the number of
packets per block for this $\mathcal C$ and divide by $l^d$.
For a translation on the smaller torus, translate the test cube
back first. Splitting at the periods costs at most $2^{d+1}$
pieces. Each piece meets only boundedly many original grid cubes of
the testing side length. The multiplicity bound at side one thus
still holds and we recolor if necessary. For $l\ge s$ the block
bound was for the entire multiset, so it remains true for the
new colors. No bound depends on the size of the translation.
\end{proof}

\subsection{Distribution and truncation at short scales}
Work with $s^2\le M$ throughout this subsection. Fix any test
set $Y\subseteq P$ in the blocks under consideration and form the lists
from $Y$. The quantities $Z,H,D,\lambda,\mathcal E$ always refer to
the original configuration on $P$, even if $Y$ is very small.
In each color class for a fixed $\mathcal C$ with $e_{\mathcal C}>0$, let $\rho Z$
be the count of samples with $|c_T|\ge z\sqrt{e_{\mathcal C}}$, where $z>0$.
If $\rho>0$, the threshold at $N$ is $\lambda z s^{-d/p}$ and
\[
 \lambda z s^{-d/p}(\rho Z/N^d)^{1/p}
  =\lambda(Z/M^d)^{1/p} z \rho^{1/p}.
\]
Take $P'$ to be this color subclass after the threshold is imposed.
The inequality $D_N(P')/D\le\max(\rho s^d,(\rho s^d)^{-1})$ follows since the
normalized count changes by $\rho s^d$. Since $N=M/s\le M_0$, the
same finite supremum applies at both scales. Hence
\[
 \lambda(Z/M^d)^{1/p} z\rho^{1/p}
 \le \B H_N(P')^\varepsilon D_N(P')^\tau .
\]
Substituting \eqref{cost} and using \eqref{foldineq} gives
\begin{equation}\label{distribution}
 z \rho^{1/p}\lesssim \mathcal E
  (s^{2d+1+C_d\eta}/A)^\varepsilon s^{d\tau}
  \max(\rho,\rho^{-1})^\tau .
\end{equation}
The same bound applies to coefficients evaluated at translated sample
positions by the last assertion of \Lem{fold}.

Fix the truncation exponent $L_0=1000(d+2)^2$.
For $s^{-L_0}\le z\le s^{L_0}$, solving separately for $\rho\ge1$ and
$\rho<1$ and summing over colors gives
\begin{equation}\label{levels}
 \#\{(B,T):T\text{ listed for }{\mathcal C},\ |c_T|\ge z\sqrt{e_{\mathcal C}}\}
 \lesssim Z \mathcal E^{2p} z^{-p}
       s^{C_d(\eta+\tau)}(s^{2d+1}/A)^{p\varepsilon}.
\end{equation}
For $\rho\ge1$ we raise the right hand side of \eqref{distribution},
after moving the power of $\rho$ to the left and dividing by $z$,
to the power $(1/p-\tau)^{-1}$. For $0<\rho<1$ the power is
$(1/p+\tau)^{-1}$. Both differ from $p$ by at most $C_d\tau$ and
are at most $2p$. Only $\mathcal E$ may be arbitrarily large
relative to powers of $s$, and we use $\mathcal E\ge1$ for it. The logarithms of $z$ and
$s^{2d+1}/A$ have absolute value at most $C_d\log s$ since
$1\le A\le s^{2d+2}$. This accounts for the loss $s^{C_d\tau}$,
uniformly for sufficiently small $\varepsilon,\tau$.

Retain only packets with $e_{\mathcal C}\ge s^{-10L_0}$ and
$s^{-L_0}\le |c_T|/\sqrt{e_{\mathcal C}}\le s^{L_0}$. Group them by
$1/(2J)<e_{\mathcal C}\le1/J$ with dyadic $J\ge1$. In such a class there are
at most $2J$ distinct frequency cubes. Summing \eqref{levels} over dyadic
thresholds in the closed window yields
\begin{equation}\label{shortbudget}
 \sum_{B,T\text{ in class }J}|c_T|^p
 \lesssim Z J^{1-p/2} \mathcal E^{2p}
     s^{C_d(\eta+\tau)}(s^{2d+1}/A)^{p\varepsilon}\log(2s).
\end{equation}
Here and below class sums refer to listed packets, with block labels.
There are at most $C_d\log s$ classes and at most $C_d\log s$ dyadic
amplitude levels in any one class.

The next estimate is uniform in the translation of the sampling
lattice. This allows us to sum the tails independently of $M$.

\begin{claim}[Translated square sum]
For $e_{\mathcal C}>0$, choose for each $s$-cube $Q$ meeting $Y$ a nearest
lattice point $j_Q\in\Z^{d+1}$ to $D_0\Psi_{\mathcal C}(z_Q)$. For sufficiently
small $\varepsilon,\tau,\eta>0$ and every $k\in\Z^{d+1}$,
\[
 \sum_{z\in Y}
 \left|G_{\mathcal C}\big((j_{Q_s(z)}+k)/D_0\big)\right|^2
 \lesssim_d e_{\mathcal C}\mathcal E^2 s^{C_d}Z .
\]
\end{claim}

\begin{proof}
The indices $j_Q$ occur in the untruncated lists by the choice of
the adjacency constant. Keep one occurrence of each such index per
block, retaining its block label. There are at most $\#Y\le Z$
occurrences. Translate this sublist by $k/D_0$ and use
\eqref{distribution} with $A=1$. In each color the count at any
positive threshold $z\sqrt{e_{\mathcal C}}$ is at most $Z$, so $\rho\le1$ and
\[
 \rho\le(C_d\mathcal E s^{C_d}/z)^{1/(1/p+\tau)}.
\]
In each time layer a fixed nearest index comes from boundedly many
spatial cubes, because their centers, mapped by $\Psi_{\mathcal C}$ at fixed
time, form a translate of the unit lattice in space. Restoring
repetitions within a block therefore costs at most $C_ds^{d+2}$,
from the $s$ layers and at most $s^{d+1}$ points per cube.
Take $\tau$ small enough that $1/(1/p+\tau)\ge(2+p)/2>2$.
After summing over colors and restoring repetitions, the fraction of
points of $Y$ above threshold, measured relative to $Z$, is bounded by
$\min\{1,(C_d\mathcal E s^{C_d}/z)^{(2+p)/2}\}$, increasing the constants
if necessary. Integration against $2z\,dz$ gives the estimate
after restoring the factor $e_{\mathcal C}$. The translation bound in
\Lem{fold} makes the estimate uniform in $k$.
\end{proof}

\begin{lemma}[Short-scale tails]\label{tail}
For all sufficiently small $\varepsilon,\tau,\eta>0$ depending
only on $d$, form the lists from $Y$ as above. There is an exceptional set
$Y_{\mathrm{exc}}\subseteq Y$ with
$\#Y_{\mathrm{exc}}\le C_{d,\eta}\mathcal E^{C_d}Zs^{-50d}$ such that
at each $z\in Y\setminus Y_{\mathrm{exc}}$,
\[
 \sum_{T\text{ not adjacent to }Q_s(z)} |F_T(z)|
 +\sum_{\substack{T\text{ adjacent to }Q_s(z)\\
                   T\text{ discarded in the block of }z}} |F_T(z)|
 \le C_d s^{-30d}.
\]
The first sum is over the full expansion \eqref{packetexp}, including
unlisted packets. Thus $w(z)$ can be approximated by the full
retained list in its block or by the adjacent members of that list.
The absolute bound also controls the nonadjacent part of any sublist.
\end{lemma}

\begin{proof}
Apply \eqref{levels} at $s^{L_0}$ and discard points of $Y$ adjacent
to an above-window packet. Such a packet belongs to the list of
the block of that point. There are at most $C_ds^d$ frequency
cubes and at most $s^{2d+2}$ points per block. Hence the fraction
of $Z$ discarded in this step is bounded by
\[
 C_d \mathcal E^{2p}
 s^{3d+2-pL_0+C_d(\eta+\tau)+(2d+1)p\varepsilon}
 \le C_d\mathcal E^{2p}s^{-50d}
\]
for sufficiently small $\eta,\tau,\varepsilon$, independently of $M$.
Among the remaining adjacent packets, those below the amplitude
window satisfy $|c_T|\le s^{-L_0}$. Those in the window with
$e_{\mathcal C}<s^{-10L_0}$ satisfy $|c_T|\le s^{L_0}\sqrt{e_{\mathcal C}}\le s^{-4L_0}$.
The polynomial bounds on the adjacent counts suffice in both cases.

For each $\mathcal C$ use the nearest indices in the claim and write
$j=j_{Q_s(z)}+k$ in \eqref{packetexp}. For a nonadjacent term
$|k|\gtrsim s^\eta$, and the profile at any point of $Q_s(z)$
is bounded by $C_{N'}(1+|k|)^{-N'}$ for every integer $N'>0$.
By the triangle inequality in $\ell^2(Y)$ and the translated
square sum, the norm of the absolute nonadjacent sum is at most
\[
 C_{d,N'}\mathcal E Z^{1/2}s^{C_d}
 \left(s^{-d/2}\sum_{\mathcal C}\sqrt{e_{\mathcal C}}\right)
 \sum_{|k|\gtrsim s^\eta}(1+|k|)^{-N'}.
\]
The parenthesis is bounded by Cauchy--Schwarz. The last sum is at
most $C_{d,N'}s^{-\eta(N'-d-1)}$ for $N'>d+1$. Choose $N'$ after
$\eta$ to make the norm at most
$C_{d,\eta}\mathcal E Z^{1/2}s^{-100d}$. Chebyshev at threshold
$s^{-30d}$ costs at most $C_{d,\eta}\mathcal E^2 Zs^{-140d}$ points.
\end{proof}

\subsection{Estimates at fixed powers of the frequency}
Suppose $s=M^{\upsilon+o(1)}$ for fixed $0<\upsilon\le1$ and $\lambda=M^{o(1)}$.
Work now on the entire extended domain, with no density condition.
For each $\mathcal C$ we have
\begin{align}
 \sum_{B,T\text{ for }{\mathcal C}}|c_T|^p
 &\lesssim s^{C_d\eta} \ell_s^d M^{d+o(1)}e_{\mathcal C}^{p/2} ,
 \label{longbudget}\\
 \sum_{T\text{ for }B,{\mathcal C}}|c_T|^2
 &\lesssim s^{C_d\eta} \ell_s^d M^{d-2\beta+o(1)}e_{\mathcal C}
             \qquad(s^2\ge M).\label{blockbudget}
\end{align}
The second estimate holds for each single block $B$.

To prove \eqref{longbudget}, recall that $\Psi_{\mathcal C}$ identifies the two
period lattices. Each folded position has lifts in original
coordinates separated by the original periods. The lifts of listed
centers lie within $C_ds^{2+\eta}$ of $\widetilde\Omega$. Since
$s^2\le\widetilde M$ and $s^2\le M^2$, there are at most
$C_d\ell_s^d s^{C_d\eta}$ such lifts per position.
Each lift can be listed by at most $C_ds^{C_d\eta}$ blocks.
The sampling lattice gives boundedly many distinct positions per
folded unit cube. Increasing $C_d$ in the exponent gives the same
bound on total multiplicity. Apply the discrete part of \eqref{moment}
at $N$ to \eqref{transfer} and use $s^dN^d=M^d$. The factors
$\lambda^{-p}$ and $N^\xi$ enter the $M^{o(1)}$ loss, the latter
since $\xi>0$ is arbitrary.

For \eqref{blockbudget}, a single block has at most $C_d s^\eta$ sample time
levels. At each level the spatial multiplicity after folding is
at most $C_d s^{C_d\eta}\ell_s^d$. At any fixed $t'$ the sum of squares of
$v_{N,g^{\mathcal C}}(\cdot,t')$ on a sample set of spatial unit multiplicity
in one period is bounded by a constant times
\[
 \int_{[0,N)^d}|v_{N,g^{\mathcal C}}(x',t')|^2\,dx'=N^{d-2\beta}.
\]
This follows by a spatial reproducing kernel and unitarity.
Now apply \eqref{transfer} and $s^{2d/p}N^{d-2\beta}=M^{d-2\beta}$.

The nonadjacent tail can now be estimated pointwise. Since
$|c_T|\lesssim s^{d/2}M^{d/2}\sqrt{e_{\mathcal C}}/\lambda$, the sum of the
absolute values of these terms is at most
\[
 C_{d,N'}s^d M^{d/2}\lambda^{-1}s^{-\eta(N'-d-1)}
 \le M^{-100d}
\]
for large $M$, choosing the decay order $N'$ after $\upsilon,\eta$.
Here $\log s/\log M\to\upsilon>0$ is essential. We may discard all directions with
$e_{\mathcal C}<M^{-1000d}$ and all coefficients with $|c_T|<M^{-1000d}$.
The first assertion follows by the same trivial bound with the
extra factor $\sqrt{e_{\mathcal C}}$ and the second by counting adjacent packets.
The sum of the absolute values of discarded adjacent terms is at
most $M^{-100d}$
for large $M$. Each of $e_{\mathcal C}$ and $|c_T|$ has at most $C_d\log M$
retained dyadic levels.
In particular \eqref{longbudget} summed over a class $J$ gains the
factor $J^{1-p/2}$ exactly as in \eqref{shortbudget}.

\section{Dense cubes and frequency slabs}\label{strips}
Fix the deficit in the local counting exponent and the exponent
for the mass of a frequency slab by requiring
\[
 \kappa=\frac25,\qquad 0<8p\theta<\kappa(1-p/p_*).
\]
All constants multiplying $\eta$ in exponents in \Sect{rescale}
are independent of sufficiently small $\varepsilon,\tau,\eta$.

\begin{lemma}\label{dense}
For small fixed $\varepsilon>0$, $\tau=\varepsilon^2$, and a near
extremizer, one can retain a subset $P_1\subseteq P$ of size at least
$9Z/10$ such that
\begin{equation}\label{sparse}
 \#(P_1\cap Q_l)\le C_{d,\varepsilon}l^{d+1-\kappa}
 \qquad(1\le l\le M).
\end{equation}
\end{lemma}
\begin{proof}
For $2\le s$ with $s^2\le M$ select the blocks containing at least
$A=c\,s^{2(d+1-\kappa)}$ points, with $c>0$ fixed. We may assume
$s$ large. Take $Y$ to be the union of the samples of $P$ in these
blocks, and use $g=a$ in \Sect{rescale}. For each class $J$ apply
\Lem{discrete} on every selected block to the sum of the entire
retained list for that class. The adjacent count is
$\lesssim Js^{C_d\eta}$. Since $s^{d+2}|s^{-d/2}c_T|^p=|c_T|^p$,
the factor $J^{p/2-1}$ cancels $J^{1-p/2}$ in \eqref{shortbudget}
after summing the blocks. On $Y$ outside the exceptional set,
\Lem{tail} gives a lower bound $1/2$ for the modulus of the sum
of the retained lists. The triangle inequality in $\ell^p$ over at
most $C_d\log s$ classes costs at most $C_d(\log(2s))^p$ after
taking the $p$th power. As $|w|\ge1$, $\mathcal E\le2$
and $s^{2d+1}/A=c^{-1}s^{-1/5}$, the fraction of all points in
these blocks is at most
\[
 C_{d,c,\eta,\xi}
 \left(s^{-p\varepsilon/5+C_d(\varepsilon^2+\eta)+\xi}
             \log^{p+1}(2s)+s^{-50d}\right).
\]
Choose $\varepsilon$ sufficiently small, then $\eta,\xi$ small
depending on $\varepsilon$. The fraction is then bounded by
$C_{d,c,\varepsilon}s^{-p\varepsilon/10}$.

For an odd dyadic exponent of $l$, split a cube of side $l$ into its
children. If it has at least $l^{d+1-\kappa}$ points, at least half
lie in children with count at least
$2^{-1-\kappa}(l/2)^{d+1-\kappa}$. The estimate thus sums over
all dyadic $l$. Discard points in cubes with count exceeding
$l^{d+1-\kappa}$ above a sufficiently large fixed scale. The total
discarded is at most $Z/10$. Below that scale use the unit count.
\end{proof}

\subsection{Slab estimates}
For the short-scale estimate take $\varepsilon,\tau>0$ sufficiently
small in terms of $d$. Suppose $Y\subseteq P$ has at most
$C_Ys^{d+1-\kappa}$ points in each
$s$-cube, with $C_Y\ge1$. Let $g$ be any admissible vector supported
where $n/M\in E_{1/s}$. For $s^2\le M$ there exists $Y_{\mathrm{exc}}\subseteq Y$
such that
\begin{align}
 \#Y_{\mathrm{exc}}&\lesssim_d \mathcal E^{C_d} Z s^{-40d},\notag\\
 \sum_{Y\setminus Y_{\mathrm{exc}}}|v_{M,g}/\lambda|^p
 &\lesssim_d Z \mathcal E^{C_d} C_Y^{1-p/p_*} s^{-2p\theta} .\label{stripshort}
\end{align}
At $s=1$ one may take $Y_{\mathrm{exc}}=Y$. For $s\ge2$ use $A=1$,
separate the classes $J$ further by dyadic
$|c_T|$, and use the second assertion of \Lem{discrete}.
All the packet velocities are in the indicated slab.
As before, the two powers of $J$ cancel. Dividing by $Z$, the
$p$th power of the norm of the retained sums on $Y$ is bounded by
\[
 C_{d,\eta,\xi}\mathcal E^{2p} C_Y^{1-p/p_*}
 s^{-\kappa(1-p/p_*)+(2d+1)p\varepsilon+C_d(\tau+\eta)+\xi}
 (\log(2s))^{2p+1}.
\]
The logarithmic factors come from \eqref{shortbudget} and the
sum over at most $C_d(\log(2s))^2$ classes.
First fix $\eta,\xi>0$ depending only on $d$ and then
restrict $\varepsilon,\tau$ to a fixed interval near zero so that
the positive terms of the exponent sum to less than
$\kappa(1-p/p_*)/2$. The margin in the choice of $\theta$ absorbs
the logarithm. Outside the exceptional set of \Lem{tail} the error
after division by $Z$ in the $p$th power estimate is bounded by
$C_d s^{-30dp}$. This proves \eqref{stripshort}.

We will also need a bound along sequences with
\begin{equation}\label{massive}
 Z=M^{d+o(1)},\qquad H,\lambda=M^{o(1)}.
\end{equation}
For the same slab support one has, uniformly for $1\le s\le M$,
\begin{equation}\label{striplong}
 \sum_P |v_{M,g}/\lambda|^p\le Z M^{o(1)}s^{-2p\theta}.
\end{equation}
Indeed, on any subsequence with $\log_M s\to\upsilon>0$, use
\eqref{longbudget} on the copies of $P$. Each occupied $s$-cube
contains at most $Hs^d$ points, since $s$ divides $M$ and the
copied grid is aligned. In \Lem{discrete} take $C_Y=H$, using
$d\le d+1-\kappa$. Splitting by $J$ and amplitude as above, the
powers of $J$ cancel again. Division by the exact number
$\ell_s^d$ of copies and by $Z$ gives the bound
\[
 M^{o(1)}
 s^{-\kappa(1-p/p_*)+C_d\eta+\xi}
\]
for the normalized sum, since $H$, $M^d/Z$ and powers of $\log M$
are $M^{o(1)}$. The pointwise tails are negligible. Fix $\eta,\xi$
as above, decreasing them if necessary. If
$\log_M s\to0$, \eqref{moment} suffices. For uniformity, if the ratio of the left side to
$Zs^{-2p\theta}$ exceeded $M^{\epsilon_1}$ for a fixed $\epsilon_1>0$
along a sequence of choices, pass to a subsequence on which $\log_M s$
converges. Both possible cases just considered give a contradiction.

\begin{lemma}[Removing concentrated frequencies]\label{remove}
Consider a sequence of admissible configurations with
$|v_{M,a}|\ge\lambda$ on $P$. Let $Y'\subseteq Y\subseteq P$ satisfy
$\#Y'\ge ZR^{-o(1)}$. Assume one of the following two sets of hypotheses.
\begin{enumerate}[label=\textup{(\roman*)}]
\item\label{smallsetting} $R\to\infty$, $\log_R M\to\infty$,
$\varepsilon,\tau\to0$, $\mathcal E=R^{o(1)}$, and
$\#(Y\cap Q_l)\le C_Y l^{d+1-\kappa}$ for $1\le l\le M$ with $C_Y=R^{o(1)}$.
\item\label{bigsetting} $R=M\to\infty$ and \eqref{massive} holds.
\end{enumerate}
There is a restriction $g$ of $a$ such that $|v_{M,g}|\ge\lambda/2$
on at least half of $Y'$ and, for the fixed $\theta$ chosen above,
\begin{equation}\label{disp}
 \sum_{n/M\in E_u}|g_n|^2\le R^{o(1)}u^\theta
 \quad\text{for every affine hyperplane }E.
\end{equation}
The widths range from $M^{-1/2}$ to $1$ in \ref{smallsetting},
and from $M^{-1}$ to $1$ in \ref{bigsetting}.
\end{lemma}

\begin{proof}
Start with a dyadic width $u_0=R^{-o(1)}$
tending to zero at a rate specified below. In decreasing order of dyadic
width $u\le u_0$ down to the prescribed minimum, remove all remaining
coefficients in any $E_u$ with remaining squared mass greater than
$u^\theta$. Repeat at that width until no such slab remains.
At most $u^{-\theta}$ pieces are removed at that width.

Normalize each removed piece separately and use \eqref{stripshort}
or \eqref{striplong} with $s=1/u$. In case \ref{smallsetting}
the union of the exceptional sets has size
$\lesssim ZR^{o(1)}u_0^{40d-\theta}$. On the other points, restore
the norms of the pieces. Their sum of norms at a given width is
at most $u^{-\theta/2}$ by Cauchy--Schwarz and disjointness.
The $\ell^p$ norm of the removed evolution divided by $\lambda$
is therefore at most
\[
 Z^{1/p}R^{o(1)}\sum_{u\le u_0}u^{3\theta/2}
 \lesssim Z^{1/p}R^{o(1)}u_0^{3\theta/2}.
\]
After division by $\#Y'$, the exceptional fraction and the fraction
where the removed evolution exceeds $\lambda/2$ are together at most
\[
 R^{o(1)}\big(u_0^{40d-\theta}+u_0^{3p\theta/2}\big).
\]
The factor includes $Z/\#Y'$ and is uniform in $u_0$ and in
the choices of removed pieces. Indeed, both slab bounds hold for
every normalized piece before any deletion. All width sums here
are geometric, even if $\log M$ is much larger than any power of
$R$. To see the choice of $u_0$ explicitly, majorize the prefactor
by $R^{\epsilon_R}$ with $\epsilon_R\downarrow0$. Take the largest
dyadic width at most
\[
 R^{-\sqrt{\epsilon_R}-(\log R)^{-1/2}} .
\]
This exceeds the minimum width eventually, has reciprocal
$R^{o(1)}$, and makes the displayed exceptional fraction tend to
zero. Subsequent deletions can only decrease slab masses. For $u>u_0$ use the total
mass bound, and for intermediate widths round up. This gives
\eqref{disp}.
\end{proof}

\section{Packet incidences and local restriction}\label{geometry}

We use a single packet class at each scale. Counting incidences
first forces many directions on a common collection of cubes.
Two choices of weights then give a lower bound for the number of
occupied cubes and, on large blocks, an upper bound for the energy
per direction. Local restriction supplies the complementary lower
bound for that energy.

\smallskip\noindent\emph{Order of choices.}
In the short-scale application, \Lem{remove} is applied at scale $R$
before the packet scale $s$ is chosen. The diagonal choice in
\Lem{short} converts the losses measured at $R$ into $s^{o(1)}$.
Only after \Lem{fixedparameters} do we use \eqref{near} with fixed
exponents in the proof of \Prop{samples}. At a fixed positive power
of $M$, losses of size $M^{o(1)}$ are then also $s^{o(1)}$.

Let $s\to\infty$ and assume either
\begin{enumerate}[label=\textup{(\alph*)}]
\item\label{shortcase} $s^2\le M$, $\varepsilon,\tau\to0$ and
$\mathcal E=s^{o(1)}$ in \eqref{cost}, or
\item\label{longcase} $s=M^{\upsilon+o(1)}$ for fixed $0<\upsilon\le1$,
$Z=M^{d+o(1)}$ and $\lambda=M^{o(1)}$.
\end{enumerate}
In case \ref{longcase} we use only the full-period bounds. The set
$P$ fixes the reference count $Z=\#P$. The lower bound on the
evolution is required only on the subset $Y$ below.
Suppose
$Y\subseteq P$ has $\#Y\ge Zs^{-o(1)}$ and for an admissible $g$ we have
\begin{equation}\label{geomdata}
 |v_{M,g}|\ge\lambda/2\text{ on }Y,\qquad
 \sum_{n/M\in E_u}|g_n|^2\le s^{o(1)}u^\theta\quad(1/s\le u\le1).
\end{equation}
Here the second bound holds for every affine hyperplane $E$.
Assume each occupied $s$-cube has $m s^{o(1)}$ points of $Y$,
uniformly over the cubes. With $\ell_s$ as in \Sect{rescale}, set
\[
 \widetilde Y=\bigcup_{\nu\in\{0,\ldots,\ell_s-1\}^d}
      \bigl(Y+(M\nu,0)\bigr)\subseteq\widetilde\Omega,
 \qquad \#\widetilde Y=\ell_s^d\#Y .
\]
Since $s$ divides $M$, each occupied $s$-cube in the extended domain
contains $ms^{o(1)}$ points of $\widetilde Y$. The same translation
argument preserves every dyadic counting bound at sides $l\le s$.
We count occupied cubes before discarding any exceptional samples.

We take $\eta$ and the decoupling loss $\xi$ tending to zero
sufficiently slowly. More precisely, for each integer $i$ first
choose positive parameters giving total explicit loss less than
$1/i$ in the exponent of $s$, and then take $s$ sufficiently large
to absorb the resulting fixed constants into $s^{1/i}$. The same
convention is used for the arbitrary power losses in local restriction.
In case \ref{longcase} the exponent $\upsilon$ is fixed before making these
choices. In both cases choose the decay orders for the tails after
$\eta$ at each step. Increase the threshold for $s$ until all
corresponding estimates hold. Taking successive thresholds strictly
increasing and using the $i$th parameters between consecutive thresholds
implements the choice on the entire sequence. No factor $M^{o(1)}$ is converted into $s^{o(1)}$ in
case \ref{shortcase}.

Form the packet lists from $\widetilde Y$ as in \Sect{rescale}.
For each block $B$ let $\Q_B$ consist of the $s$-cubes in $B$ meeting
$\widetilde Y$. For a packet $T=({\mathcal C},j)$ listed in $B$, put
\[
 K_B=\#\Q_B,\qquad
 b_T=\#\{Q\in\Q_B:T\text{ is adjacent to }Q\}.
\]
The block label is part of the listing, so $b_T$ may differ
between two occurrences of the same packet. Both counts are
taken before removing any exceptional samples. After truncation,
group the retained packets over all blocks by the common dyadic
parameters $J,U,b$ determined by
\[
 (2J)^{-1}<e_{\mathcal C}\le J^{-1},\qquad
 U\le |c_T|^2/e_{\mathcal C}<2U,\qquad b\le b_T<2b .
\]
Here $J$ and $b$ are dyadic numbers at least one, whereas $U$ ranges
over all positive dyadic numbers. In particular, the relative energy
$|c_T|^2/e_{\mathcal C}$ may be smaller than one.

\begin{prop}\label{inc}
For some class $(J,U,b)$ and block $B$ with $K=K_B>0$ and
$1\le b\le s^{1+o(1)}$, we have
\begin{align}
 b&\ge s^{-o(1)}U^{p/2}/m,\qquad
 K\ge s^{-o(1)}b^{d+1}, \label{kak}\\
 K^{d/(d+1)} U&\le s^{o(1)}\ell_s^d M^{d-2\beta}
 \quad\text{in case \ref{longcase} if }s^2\ge M.\label{kakenergy}
\end{align}
For each frequency cube $\mathcal C$ of positive energy, the packets of
this class listed in $B$ determine at most $s^{o(1)}K/b$ tubes of
radius $s^{1+o(1)}$ parallel to $(2\zeta_{\mathcal C},1)$. Let $X_{\mathcal C}$ be the set
of centers $z_Q$, $Q\in\Q_B$, that lie in at least one such tube
for $\mathcal C$. If no such packet occurs, set $X_{\mathcal C}=\varnothing$. Then
\begin{equation}\label{hits}
 \sum_{\mathcal C} e_{\mathcal C}\,\#X_{\mathcal C}\ge K s^{-o(1)} .
\end{equation}
In addition, the following lower bounds on $U$ hold.
\begin{enumerate}[label=\textup{(\roman*)}]
\item For fixed $0\le\alpha\le d+1$, suppose
$\#(Y\cap Q_l)\le s^{o(1)}l^\alpha$ for every dyadic cube $Q_l$
with $1\le l\le s$. Then
\begin{equation}\label{fractal}
 U\ge m s^{-\alpha/(d+1)-o(1)}.
\end{equation}
\item Suppose $\#(Y\cap Q_l)\le s^{o(1)}l^{d/2}$ for every $Q_l$
with $1\le l\le s_0$, where $1\le s_0\le s$ is dyadic. Then
\begin{equation}\label{schur1}
 U\ge m(s_0/s)s^{-o(1)} .
\end{equation}
\end{enumerate}
\end{prop}

\begin{proof}
The incidence bounds in \Sect{rescale} give, for each block $B$
and frequency cube $\mathcal C$,
\begin{equation}\label{multiplicity}
 b_T\le s^{1+o(1)},\qquad
 \sum_{T\text{ for }B,{\mathcal C}} b_T\le K_Bs^{o(1)} .
\end{equation}
There are at most $C_d(\log(2s))^3$ nonempty classes in
case \ref{shortcase} and at most $C_d(\log(2M))^3$ in
case \ref{longcase}, by the truncations in \Sect{rescale}
and \eqref{multiplicity}. Both bounds are $s^{o(1)}$ in
their respective ranges. By \eqref{shortbudget}
with $A=1$ or \eqref{longbudget}, each satisfies
\begin{equation}\label{common}
 \sum_{B,T\text{ in class}} |c_T|^p
 \le \ell_s^d Z J^{1-p/2}s^{o(1)} .
\end{equation}

\smallskip\noindent\emph{Step 1. Selection of a common packet class.}
In case \ref{shortcase} we have $\widetilde Y=Y$, and \Lem{tail}
excludes at most a fraction $s^{-50d+o(1)}$ of $Y$ since
$\mathcal E^{C_d}Z/\#Y=s^{o(1)}$. In case \ref{longcase} the
pointwise tail bound holds throughout $\widetilde Y$. By
\eqref{geomdata}, the sum of the retained packets in the block
containing each remaining point has modulus at least $1/3$ there.
Assign the point to a class whose sum has largest modulus at that
point. There are only $s^{o(1)}$ classes across all blocks, so
the triangle inequality gives a lower bound of $s^{-o(1)}$ for the
modulus of the assigned sum. By pigeonholing, one class receives
at least $\ell_s^d Zs^{-o(1)}$ points. Fix this class
and its parameters $J,U,b$ for the rest of the proof. In each
block $B$ write $F_B$ for the sum of all its listed packets in this
class. We keep the lists and the original counts $K_B,b_T$ fixed
throughout the selection of samples.

There are $\ell_s^d(Z/m)s^{o(1)}$ occupied cubes.
Among the points assigned to the fixed class, discard those in
cubes with fewer than half the average number of such points per
occupied cube. At least half the points assigned to the class remain.
Denote the remaining set by $Y_{\mathrm{sel}}\subseteq\widetilde Y$. Thus
\[
 \#Y_{\mathrm{sel}}\ge \ell_s^d Zs^{-o(1)},\qquad
 \#(Y_{\mathrm{sel}}\cap Q)=m s^{o(1)}
 \quad\text{if }Y_{\mathrm{sel}}\cap Q\ne\varnothing .
\]

\smallskip\noindent\emph{Step 2. Incidence estimates.}
For each such $Q$ let $J_Q$ count the packets of the fixed class
in its block that are adjacent to $Q$. We have $J_Q\ge1$ for large
$s$, since $|F_B|\ge s^{-o(1)}$ on $Y_{\mathrm{sel}}\cap B$ and the
absolute sum of the nonadjacent terms there is negligible.
For any $J_0\ge1$ apply \eqref{discreteineq} in each block to
$F_B$, restricting only the sample points to cubes with $J_Q\le J_0$.
Since $s^{d+2}|s^{-d/2}c_T|^p=|c_T|^p$, summing in $B$ and using
\eqref{common} gives
\begin{align*}
 s^{-o(1)}\#\{z\in Y_{\mathrm{sel}}:J_{Q_s(z)}\le J_0\}
 &\le \sum_B\ \sum_{\substack{z\in Y_{\mathrm{sel}}\cap B\\J_{Q_s(z)}\le J_0}}
          |F_B(z)|^p\\
 &\le s^{o(1)}J_0^{p/2-1}\sum_{B,T\text{ in class}}|c_T|^p\\
 &\le s^{o(1)}\ell_s^d Z (J_0/J)^{2/d}.
\end{align*}
Here $p/2-1=2/d$, and the loss is uniform in $J_0$ by
\Lem{discrete}. Dividing by the lower bound for $\#Y_{\mathrm{sel}}$ yields
\[
 \frac{\#\{z\in Y_{\mathrm{sel}}:J_{Q_s(z)}\le J_0\}}{\#Y_{\mathrm{sel}}}
 \le s^{o(1)}(J_0/J)^{2/d}.
\]

Take $J_0$ to be a median of $J_{Q_s(z)}$ over $z\in Y_{\mathrm{sel}}$,
with one entry per point. At least half the entries are at most
$J_0$, so the last inequality gives $J_0\ge Js^{-o(1)}$.
Select every cube $Q$ meeting $Y_{\mathrm{sel}}$ with $J_Q\ge J_0$
and all points of $Y_{\mathrm{sel}}$ in these cubes. Including ties
ensures that at least half the points are selected.
The upper occupancy bound gives at least
$\ell_s^d(Z/m)s^{-o(1)}$ selected cubes, each still
containing at least $ms^{-o(1)}$ selected points.

Sum $|c_T|^p$ over incidences between selected cubes and adjacent
packets of the class in their respective blocks. Each cube contributes
at least $Js^{-o(1)}(U/J)^{p/2}$, since $|c_T|^2\approx U/J$.
Conversely, each listed packet contributes at most $b_T<2b$ times.
Using \eqref{common} and cancelling the spatial replication factor gives
\[
 (Z/m)J(U/J)^{p/2}s^{-o(1)}
 \le b Z J^{1-p/2}s^{o(1)} .
\]
Cancelling $ZJ^{1-p/2}$ proves the first inequality of \eqref{kak}.

\smallskip\noindent\emph{Step 3. Transverse directions and multilinear Kakeya estimates.}
At most $s^{o(1)}$ adjacent packets in a cube come from any one
frequency cube $\mathcal C$. Hence every selected cube sees at least
$Js^{-o(1)}$ distinct directions, each of mass $e_{\mathcal C}\approx J^{-1}$.
Their total mass is at least $s^{-o(1)}$.

Over all blocks at least a fraction $s^{-o(1)}$ of the original
occupied cubes are selected. Averaging the selected fractions with
weights $K_B$ gives a nonempty block $B$ in which at least
$K_Bs^{-o(1)}$ cubes are selected. Fix this block and set
$K=K_B=\#\Q_B$. All subsequent estimates use this block and the class
$(J,U,b)$ fixed in Step~1.
Each packet of the class in this block determines a tube of radius
$C_ds^{1+\eta}$ about the line
$y-2t\zeta_{\mathcal C}=(s/D_0)(j_1,\ldots,j_d)$,
containing all adjacent cubes. By \eqref{multiplicity} and $b_T\ge b$ there are at
most $s^{o(1)}K/b$ such tubes for each $\mathcal C$. Summing the direction
masses over the selected cubes of this block gives \eqref{hits}.

We need $d+1$ transverse collections, with a common choice on many
of these cubes. Take $\omega=s^{-o(1)}\to0$ sufficiently small
that every slab of width $C_d\omega$ has mass less than half
the preceding lower bound. This is possible by \eqref{geomdata},
also for mass placed at $\zeta_{\mathcal C}$, since the frequency cubes have
diameter at most $C_d/s$. For example, if the uniform mass lower
bound is $s^{-a_s}$ and the slab prefactor is at most $s^{a_s}$
with $a_s\ge0$ tending to zero, take
$\omega=s^{-3a_s/\theta-(\log s)^{-1/2}}$. Then $\omega\ge 1/s$
eventually and $s^{a_s}(C_d\omega)^\theta=o(s^{-a_s})$.
In each selected cube choose $d+1$ velocity
centers successively. After the first choice restrict to centers
at distance at least $\omega$ from the affine span of the previous
ones. At least half the original available mass remains at each
step, since a proper affine subspace lies in a hyperplane.
Among the available centers choose a grid box of side
$c'_d\omega^{d+1}$ of greatest mass and select a center in it.
Every chosen box has at least $Js^{-o(1)}$ distinct available
directions. The simplex volume formula gives determinant
$\gtrsim_d\omega^d$ for the vectors $(2\zeta_{\mathcal C},1)$ at the selected
centers. The lower bound persists up to a constant for arbitrary
choices in the boxes, by multilinearity and boundedness.
There are only $s^{o(1)}$ tuples of boxes. Fix a tuple that
works on a family $\Q'_B$ of selected cubes with
\[
 \Q'_B\subseteq\Q_B,\qquad \#\Q'_B\ge K s^{-o(1)} .
\]
We use $\Q'_B$ for both lower bounds below. The upper bounds
still refer to the original lists and to $K=\#\Q_B$.

We apply the multilinear Kakeya inequality with two choices of weights.
Let $\mathcal T_i$ consist of the class packets in the chosen
block from the $i$th direction box, $1\le i\le d+1$. Scale the
$s$-cubes to unit size and identify each packet with its tube.
Cover each tube by $s^{o(1)}$ parallel cylinders of unit radius,
giving each cylinder the full weight $\omega_T$ of the tube.
The weighted sum of the covering indicators dominates
$\omega_T\ind_T$, and the total weight increases by a factor
of at most $s^{o(1)}$. The absolute determinant of any tuple of
unit directions, one from each box, is $\gtrsim_d\omega^d$.
Thus the transversality factor in Guth's multilinear Kakeya theorem
\cite[Theorem~2]{Guth} is at most $C_d\omega^{-1}=s^{o(1)}$.
Repeating cylinders gives the estimate for integer weights.
Homogeneity and approximation
then give, for arbitrary nonnegative weights,
\begin{equation}\label{multilinear}
 \int_{\R^{d+1}}\prod_{i=1}^{d+1}
     \left(\sum_{T\in\mathcal T_i}\omega_T\ind_T\right)^{1/d}
 \le s^{o(1)}
     \prod_{i=1}^{d+1}\left(\sum_{T\in\mathcal T_i}\omega_T\right)^{1/d}.
\end{equation}
Every incident tube contains the whole cube after scaling.

Take $\omega_T=e_{\mathcal C} b_T$. The total weight per box is at most
$Ks^{o(1)}$ by \eqref{multiplicity} and $\sum_{\mathcal C} e_{\mathcal C}\le1$.
On each cube of $\Q'_B$ every box contributes at
least $bs^{-o(1)}$. Thus $K b^{(d+1)/d}\le s^{o(1)}K^{(d+1)/d}$,
giving the second bound in \eqref{kak}. Next take $\omega_T=|c_T|^2$.
Each box contributes at least $Us^{-o(1)}$ on each cube of $\Q'_B$,
by the number of directions there and $|c_T|^2\approx U/J$.
When $s^2\ge M$ in case \ref{longcase}, \eqref{blockbudget}
bounds the total weight per box by $s^{o(1)}\ell_s^d M^{d-2\beta}$.
Taking the power $d/(d+1)$ in \eqref{multilinear} gives
\eqref{kakenergy}.

\smallskip\noindent\emph{Step 4. Local restriction estimates.}
Fix $Q\in\Q'_B$. Let $G$
be the sum of the packets in $F_B$ adjacent to $Q$. The absolute
tail bound for $F_B-G$ shows that $|G|\ge s^{-o(1)}$ on
at least $ms^{-o(1)}$ selected points of $Q$. Write
\[
 \mathsf{E}\varphi(y,t)=\int_{\R^d} e(y\cdot\zeta-t|\zeta|^2)\varphi(\zeta)\,d\zeta .
\]
The spatial Fourier supports of $F_T$ have bounded overlap across
$\mathcal C$, and at most $s^{o(1)}$ packets per $\mathcal C$ are adjacent to $Q$.
There are at most $2J$ frequency cubes in the class. By Plancherel,
Cauchy--Schwarz within each $\mathcal C$, and $\norm{F_T}_2\lesssim s|c_T|$,
\[
 \norm G_{L^2(\R^{d+1})}^2
 \lesssim s^{2+o(1)}\!
    \sum_{\substack{T\text{ in the class in }B\\T\text{ adjacent to }Q}}|c_T|^2
 \lesssim s^{2+o(1)}J(U/J)=s^{2+o(1)}U .
\]
The support of $\widehat G(\zeta,\omega')$ lies in
$|\omega'+|\zeta|^2|\lesssim s^{-2}$ with $\zeta$ in a fixed ball.
Set $\varphi_h(\zeta)=\widehat G(\zeta,h-|\zeta|^2)$. Slicing and
Cauchy--Schwarz in $h$ give
\begin{equation}\label{slicing}
 G=\int_{|h|\lesssim s^{-2}}e(th)\mathsf{E}\varphi_h\,dh,\qquad
 \int\norm{\varphi_h}_2\,dh
 \lesssim s^{-1}\norm G_{L^2(\R^{d+1})}\le s^{o(1)}U^{1/2}.
\end{equation}
Here the square root of the thickness $s^{-2}$ cancels the factor
$s$ in the bound for $\norm G_2$.

For $d/2<\alpha\le d+1$ we use the fractal restriction estimate of
Du and Zhang \cite[Corollary~1.7]{DZ}. On a union of unit lattice
cubes in a ball of radius $C_ds$, with at most $\Gamma l^\alpha$
cubes in any ball of radius $l\ge1$, the integral of $|\mathsf{E}\varphi|^2$
is at most
\[
 C_\xi s^{\alpha/(d+1)+\xi}\Gamma^{2/(d+1)}\norm\varphi_2^2 .
\]
Fixed changes of normalization and support radius are handled by
a fixed parabolic scaling and bounded covers. To use this estimate
on the sample points, reproduce $\mathsf{E}\varphi$ with a fixed Schwartz
kernel and apply Jensen. Sum integrals on integer translates of
the occupied unit cubes with rapidly decreasing coefficients.
Each translate obeys the same counting bound up to a fixed factor,
and a translation of the ambient ball is harmless by modulation.
Under (i) one can take $\Gamma=s^{o(1)}$. For radii up to $s$
cover balls by dyadic cubes of comparable side, using $Q$ itself
at the last scale. For larger radii use the total count in $Q$.
Applying Minkowski in \eqref{slicing} gives
\[
 m s^{-o(1)}
 \le\sum_{z\in \widetilde Y\cap Q}|G(z)|^2
 \le s^{\alpha/(d+1)+o(1)}
       \left(\int\norm{\varphi_h}_2\,dh\right)^2
 \le s^{\alpha/(d+1)+o(1)}U .
\]
This proves \eqref{fractal} in this range.

For the remaining bounds, insert a smooth compactly supported frequency cutoff
equal to one on the fixed ball in the operator $\mathsf E$.
The kernel $\mathcal K$ of $\mathsf E\mathsf E^*$ with this cutoff satisfies
\[
 |\mathcal K(y,t)|\lesssim(1+|y|+|t|)^{-d/2},\qquad
 |\mathcal K(y,t)|\lesssim_D(1+|y|)^{-D}\quad (|y|>C(1+|t|)).
\]
These follow from stationary phase for the quadratic phase and
integration by parts, respectively. To prove (ii), split
$Q$ into $s/s_0$ time intervals of length
$s_0$. On each interval apply Schur's test, using the counts up to
distance $C's_0$ by bounded covers. For a fixed row the contribution
in this range is at most
\[
 s^{o(1)}\sum_{\substack{1\le l\le s_0\\l\ \mathrm{dyadic}}}
                l^{-d/2}l^{d/2}
 \lesssim s^{o(1)}(1+\log s_0)=s^{o(1)} .
\]
Beyond that distance take $C'$ large and use rapid decay and the
unit count. Adding squared norms over the intervals and using
\eqref{slicing} gives $ms^{-o(1)}\le(s/s_0)s^{o(1)}U$.
The logarithm is used only at the level of exponents here.
The estimate for actual sample counts in \Sect{energy} will retain
the full weighted sum of occupancies.

It remains to prove (i) for $0\le\alpha\le d/2$. Since
$l^\alpha\le l^{d/2}$ for $l\ge1$, (ii) with $s_0=s$ gives
$U\ge m s^{-o(1)}$, which is at least as strong as \eqref{fractal}.
\end{proof}

\section{Excluding clustering at short scales}\label{projection}

\begin{lemma}[Uniform counts]\label{profile}
Let $R\to\infty$. If $R=M$, take $I=[0,1]$. If $\log_R M\to\infty$,
take $I=[0,\infty)$. From nonempty sample sets one can retain a
fraction at least $R^{-o(1)}$ and pass to a subsequence so that
there is a nondecreasing $(d+1)$-Lipschitz function $\gamma$ on $I$
with $\gamma(0)=0$ and the following property. For $t$ in any fixed
compact subinterval of $I$ and sufficiently large indices, every
cube of the largest dyadic side at most $R^t$ that meets the
retained set contains
\begin{equation}\label{profileeq}
 R^{\gamma(t)+o(1)}
\end{equation}
retained points. The errors are uniform on compact subintervals of $I$.
\end{lemma}

\begin{proof}
Use meshes starting at zero with mesh size tending to zero. In the
unbounded case their right endpoints tend to infinity sufficiently
slowly, staying below $\log_R M$. Both the number of mesh points
and the right endpoint can be kept below $(\log R)^{1/3}$.
At each mesh point, in order of increasing scale, sort the occupied
cubes by dyadic count and retain the class containing the most points.
The loss factor per step is at most $C_d(1+t\log R)$ by the unit
count. The total loss is $R^{o(1)}$. Dyadic nesting ensures that
each later selection removes whole cubes at every earlier mesh
scale. In particular the count in a surviving cube is unchanged
from the step at which its scale was processed. Take base-$R$
logarithms of the common dyadic lower endpoints of the counts.
At two mesh scales, every surviving parent contains at least one
surviving child and at most the side ratio to the power $d+1$
such children. Thus the monotonicity and Lipschitz inequalities
for the logarithms have errors at most $C_d/\log R$, including
the rounding of the side lengths. Interpolate linearly and
extract a locally uniformly convergent subsequence, for instance
by first taking limits on a countable dense set. Squeezing intermediate
counts between the neighboring mesh counts proves \eqref{profileeq}.
\end{proof}

\begin{lemma}[Short scales]\label{short}
In setting \ref{smallsetting} of \Lem{remove}, no subset $Y'\subseteq Y$
of at least $ZR^{-o(1)}$ points can be covered by at most
$ZR^{-d/4+o(1)}$ dyadic cubes of side $R$.
\end{lemma}

\begin{proof}
Assume the contrary. Apply \Lem{remove}, then \Lem{profile} to the
remaining large values. The assumed covering and the count on $Y$
give
\[
 \gamma(1)\ge d/4,\qquad \gamma(t)\le(d+1-\kappa)t,\qquad
 \alpha=\sup_{t>0}\gamma(t)/t\in[d/4,d+1-\kappa].
\]
Choose $a_i>0$ with $\gamma(a_i)/a_i\to\alpha$. For fixed $i$ choose a
sufficiently late member of the sequence and take $s$ to be
the largest dyadic number at most $R^{a_i}$.
We can require $s\to\infty$, $s^2\le M$, and that on $[0,2a_i]$
the multiplicative errors in \eqref{profileeq} and their reciprocals
are at most $s^{1/i}$. For this fixed $i$ it suffices to bound the
errors in the base-$R$ logarithms by $a_i/(2i)$ and to have
$\log_R s\ge a_i/2$. Impose the same requirement on the subpower
losses in \eqref{disp}, $\mathcal E$, and the inverse of the fraction
retained relative to $Z$. This is possible since $a_i$ is fixed
before the member is chosen. In particular no uniform positive
lower bound or finite upper bound on the $a_i$ is needed.

The retained set contains $s^{\alpha+o(1)}$ points in every
occupied $s$-cube and at most $s^{o(1)}l^\alpha$ points in every
$l$-cube for $1\le l\le s^2$.
For the first relation apply \eqref{profileeq} at $t=a_i$.
For the second take $t=\log_R l$ and use $\gamma(t)\le\alpha t$.
The mass bound covers the required widths because $1/s\ge M^{-1/2}$.
Apply \Prop{inc} in case \ref{shortcase} to these points as the
test set, keeping the original reference configuration. We may
take $m=s^\alpha$.
The chosen block has side $s^2$ and is not spatially replicated.
Counting its points in two ways gives
\[
 Kms^{-o(1)}\le s^{2\alpha+o(1)},\qquad K\le s^{\alpha+o(1)}.
\]

\smallskip\noindent\emph{The range $0<\alpha\le d/2$.}
In this range the upper counts are at most $s^{o(1)}l^{d/2}$
for $1\le l\le s$. Take $s_0=s$ in \eqref{schur1}. Then
$U\ge ms^{-o(1)}$, so \eqref{kak} gives
\[
 b\ge s^{2\alpha/d-o(1)},\qquad
 K\ge s^{2\alpha(d+1)/d-o(1)} .
\]
This contradicts the upper bound for $K$, since $\alpha>0$.

\smallskip\noindent\emph{The range $d/2<\alpha\le d+1-\kappa$.}
By \eqref{fractal} and \eqref{kak},
\begin{equation}\label{saturation}
 U\ge s^{d\alpha/(d+1)-o(1)},\quad
 b\ge s^{\alpha/(d+1)-o(1)},\quad K\ge s^{\alpha-o(1)}.
\end{equation}
Here $pd/(2(d+1))-1=1/(d+1)$. Combining the lower and upper
bounds for $K$ yields $K=s^{\alpha+o(1)}$.

Translate and divide the $K$ occupied cube centers by $C_ds^2$
so that they form a set $X$ in the unit ball of $\R^{d+1}$.
Write $\Delta=1/s$ and let $\N_\Delta$ denote the least number of
radius-$\Delta$ balls covering a set. Separation at scale
$\Delta/C_d$ gives $\N_\Delta(X')\approx\#X'$ for every $X'\subseteq X$. For
$\Delta\le r\le1$,
\begin{equation}\label{frostman}
 \#(X\cap B(z,r))\lesssim s^{o(1)}r^\alpha K .
\end{equation}
Indeed, count the points in cubes with centers in this ball before
rescaling, using the estimate at side comparable to $rs^2$, then
divide by the minimum occupied cube count. For radii comparable to
one use the whole block.

Put mass $e_{\mathcal C}$ on $V_{\mathcal C}=(2\zeta_{\mathcal C},1)^\perp$ for each
frequency cube of positive energy. Complete the mass to one by pushing forward the
appropriate multiple of normalized Lebesgue measure on the ball
$|\zeta|\le2$ under $\zeta\mapsto(2\zeta,1)^\perp$. The resulting
probability measure $\mu$ on the Grassmannian satisfies
\begin{equation}\label{angle}
 \mu\{V:|\proj_{V^\perp}w|\le r\}\lesssim s^{o(1)}r^\theta
 \quad(\Delta\le r\le1,\ |w|=1).
\end{equation}
For $w=(w',w_{d+1})$ the condition forces
$|2w'\cdot\zeta+w_{d+1}|\lesssim r$. For small $|w'|$ and small $r$
this is impossible. Otherwise use a slab of width $C_dr$, allowing
$C_d\Delta$ for the displacement of a frequency inside its cube,
or the total mass bound when $r$ is bounded below. This proves
\eqref{angle} by \eqref{geomdata}.

Apply \cite[Theorem~1]{He} with ambient dimension $d+1$, projection
dimension $d$, set exponent $\alpha$ and nonconcentration exponent
$\min(\alpha,\theta)/2$. In codimension one the angle with a
complementary line $\R w$ in that theorem is $|\proj_{V^\perp}w|$.
The strict inequalities $0<\alpha<d+1$ hold, and
$\N_\Delta(X)=s^{\alpha+o(1)}$, \eqref{frostman} and \eqref{angle}
give the three hypotheses, absorbing subpower factors into the
allowed fixed powers. Radii above one are automatic. Thus for
some fixed $\epsilon_0>0$, outside a family of planes of $\mu$-mass
at most $s^{-\epsilon_0}$, one has
\begin{equation}\label{Heineq}
 \N_\Delta(\proj_V X')\ge s^{d\alpha/(d+1)+\epsilon_0}
 \quad\text{whenever}\quad
 X'\subseteq X,\quad \N_\Delta(X')\ge s^{-\epsilon_0}\N_\Delta(X).
\end{equation}
Since \eqref{Heineq} holds simultaneously for all such subsets,
we may choose $X'$ separately for each plane.

For each $\mathcal C$, use the image of $X_{\mathcal C}$ from \eqref{hits} as $X'$.
After rescaling, each tube projects onto $V_{\mathcal C}$ into a ball of radius
$\Delta s^{o(1)}$. The covering number of the projection is at most
\[
 s^{o(1)}K/b\le s^{d\alpha/(d+1)+o(1)}
\]
by \eqref{saturation}, since enlarging a radius-$\Delta$ ball by a
factor $s^{o(1)}$ costs only $s^{o(1)}$ balls in fixed dimension.
For large indices this upper bound is strictly less than the bound
in \eqref{Heineq}. On nonexceptional planes the subset must
therefore have covering number less than
$s^{-\epsilon_0}\N_\Delta(X)$, giving
$\#X_{\mathcal C}\lesssim s^{-\epsilon_0}K$ by separation.
On the exceptional planes use $\#X_{\mathcal C}\le K$.
The total atomic mass on these planes is at most the exceptional
$\mu$-mass, even after completing $\mu$ to a probability measure.
Consequently
\[
 \sum_{\mathcal C}e_{\mathcal C}\,\#X_{\mathcal C}
 \lesssim K\left(s^{-\epsilon_0}\sum_{\mathcal C}e_{\mathcal C}
                   +s^{-\epsilon_0}\right)
 \lesssim Ks^{-\epsilon_0},
\]
contradicting \eqref{hits}.
\end{proof}

\begin{lemma}[Choice of fixed parameters]\label{fixedparameters}
If \Prop{samples} fails for some positive exponents, there exist
fixed $\varepsilon>0$, $\tau=\varepsilon^2$, $C,c>0$ and
$0<\delta<4/(d+2)$, and a sequence of near extremizers with
$\B_{\varepsilon,\tau}(M_0)\to\infty$, such that the sets $P_1$
from \Lem{dense} satisfy
\begin{equation}\label{freeze}
 \#\{z\in P_1:\#(P_1\cap Q_r(z))\ge r^{d/4}\}
 \le CZ r^{-c}
 \qquad(2\le r\le M^\delta,\ r\ \mathrm{dyadic})
\end{equation}
for every member of the sequence.
\end{lemma}

\begin{proof}
Since $H,D\ge1$, failure for one pair implies failure for every
sufficiently small $\varepsilon>0$ with $\tau=\varepsilon^2$.
Choose $\varepsilon_j\downarrow0$ in this range. For each $j$,
let the finite cutoffs tend to infinity along a sequence on which
$\B_{\varepsilon_j,\varepsilon_j^2}(M_0)\to\infty$. At each cutoff
choose a configuration with $\mathcal E\le2$, and fix a set $P_1$
given by \Lem{dense}.

Suppose none of these sequences admits fixed constants as in
\eqref{freeze}. For each sufficiently large $j$, use
$c=\delta=1/j$ and $C_j=j+C_{d,\varepsilon_j}$, where the second
summand is the constant in \eqref{sparse}. Choose one member of
the $j$th sequence and a dyadic $R\le M^{1/j}$ for which
\eqref{freeze} fails with $C=C_j$. Write $Y=P_1$ and let $Y'$
be the set counted on the left at $r=R$. Since
\[
 Z\ge\#Y'> C_j ZR^{-1/j},
\]
we have $R>C_j^j\to\infty$, $\log_R M\ge j$ and
$C_{d,\varepsilon_j}\le R^{1/j}$. Thus \eqref{sparse} holds with
a factor $R^{o(1)}$ and $\mathcal E\le2$ gives $\mathcal E=R^{o(1)}$.
These are the bounds required in setting \ref{smallsetting} of
\Lem{remove}. Membership in $Y'$ is constant on $P_1\cap Q_R$
for each $R$-cube. Thus every cube meeting $Y'$ contains at least
$R^{d/4}$ of its points. At most $ZR^{-d/4}$ cubes cover $Y'$,
whereas $\#Y'\ge ZR^{-1/j}$,
contradicting \Lem{short}.
\end{proof}

The diagonal choice used only $\mathcal E\le2$ from near extremality.
In particular, it used no estimate from \eqref{near} with
$\varepsilon_j\to0$. Now fix the sequence and all the constants
in \Lem{fixedparameters}. The exponents are fixed, so \eqref{near}
applies to this sequence. Sum \eqref{freeze} over dyadic sides
above a sufficiently large fixed side and up to $M^\delta$.
This discards at most $Z/10$ points. At smaller sides the unit
count suffices. The remaining $4Z/5$ or more points have counts
$\lesssim l^{d/4}$ up to $M^\delta$, with a constant independent
of $M$ on this sequence.
Apply \Lem{remove} in setting \ref{bigsetting} with $Y=P$ and
the remaining points as $Y'$.
Let $\cP$ consist of the points of $Y'$ where the restricted
evolution has modulus at least $\lambda/2$. Thus
$\cP\subseteq Y'\subseteq P_1\subseteq P$, the vector $g$ satisfies
\eqref{disp} down to $M^{-1}$, and
\begin{equation}\label{prepared}
 \#\cP\ge2Z/5,\qquad |v_{M,g}|\ge\lambda/2\ \text{on }\cP,\qquad
 \#(\cP\cap Q_l)\lesssim l^{d/4}\quad(1\le l\le M^\delta).
\end{equation}

\section{The first scale of critical clustering}\label{first}

We say that the counts reach the \emph{critical exponent} at $t>0$
when the limiting function in \Lem{profile} satisfies $\gamma(t)=dt/2$.
At this exponent the factor $l^{-d/2}$ in the Schur estimate cancels
the leading power of the count at side $l$. We locate the first scale
at which a substantial fraction of the
samples could lie in cubes of occupancy exponent $d/2$.
The two identities for the critical length from the outline are
\begin{equation}\label{length}
 R_M=M^{4/(d+2)},\qquad
 R_M^{d/2}=M^{2\beta},\qquad R_M M^{2\beta}=M^2 .
\end{equation}
In this section let $\cP$ be any sequence of sample sets with
$\#\cP=M^{d+o(1)}$ and $|v_{M,g}|\ge\lambda/2$ on $\cP$, where
$\lambda=M^{o(1)}$ and $g$ is admissible and satisfies \eqref{disp}
with $R=M$ down to $1/M$. Assume for some fixed $0<\delta<4/(d+2)$ that
\[
 \#(\cP\cap Q_l)\le M^{o(1)}l^{d/4}\qquad(1\le l\le M^\delta).
\]

\begin{prop}\label{firstprop}
For fixed $\delta<\delta'<4/(d+2)$ and any prescribed sequence
$\epsilon_M\ge0$ tending to zero, there is $c_1>0$ such that for
all sufficiently large $M$ on the given sequence and all
$M^\delta\le h\le M^{\delta'}$,
\begin{equation}\label{firstineq}
 \#\{z\in\cP:\#(\cP\cap Q_h(z))\ge M^{-\epsilon_M}h^{d/2}\}
 \le M^{d-c_1}.
\end{equation}
\end{prop}

\begin{proof}
Otherwise pass to a subsequence with $h=M^{\upsilon+o(1)}$,
$\upsilon\in[\delta,\delta']$, and $M^{d+o(1)}$ points on the left.
Keep just these points and apply \Lem{profile} at $R=M$.
There were at most $M^{d-d\upsilon/2+o(1)}$ relevant $h$-cubes.
Since later restrictions cannot increase this covering number,
the average count in surviving $h$-cubes is at least
$M^{d\upsilon/2-o(1)}$. Uniformity in \eqref{profileeq} at the moving exponent
$\log_M h\to\upsilon$ yields $\gamma(\upsilon)\ge d\upsilon/2$, whereas $\gamma(t)\le dt/4$ for $0\le t\le\delta$.
Let $a_0\in(0,\upsilon]$ be the first positive exponent at which
$\gamma(a_0)=da_0/2$, and take $s_0$ to be the largest dyadic side at
most $M^{a_0}$. Up to side $s_0$
all counts are at most $M^{o(1)}l^{d/2}$.

\smallskip\noindent\emph{Claim (propagation of maximal growth).}
For each fixed $a_0\le u<1/2$,
\[
 \gamma(u)=(d+1)u-\tfrac{d+2}{2}a_0
 \quad\Longrightarrow\quad
 \gamma(2u)=\gamma(u)+(d+1)u.
\]
We prove the packet bounds also for $u\ge1/2$, where we will use
the energy estimate instead of doubling.
\smallskip\noindent\emph{Proof of the claim and the packet bounds.} For fixed $u\in[a_0,1]$ let $s=M^{u+o(1)}\ge s_0$. Apply
\Prop{inc} in case \ref{longcase} to the retained points, using
the retained set as both the initial and the test set, with vector
$g$ and normalization $\lambda$. This application only uses the
assumptions in case \ref{longcase} and \eqref{geomdata}. Each original cube of side $s$ contains $M^{\gamma(u)+o(1)}$
retained points when occupied, by \eqref{profileeq} and continuity.
The frequency hypothesis follows from \eqref{disp}, since $u>0$ is
fixed. The copies made for $s^2>M$ preserve the counts up to side $s$. Suppose
\begin{equation}\label{fullgrowth}
 m=M^{\gamma(u)}=s^{d+1}s_0^{-(d+2)/2} M^{o(1)} .
\end{equation}
Then \eqref{schur1} and \eqref{kak} imply successively
\[
 U\ge M^{-o(1)}s^d s_0^{-d/2},\qquad
 b\ge M^{-o(1)}s,\qquad K\ge M^{-o(1)}s^{d+1}.
\]
Indeed $dp/2=d+2$ and $dp/4=(d+2)/2$, so
$(s^d s_0^{-d/2})^{p/2}/(s^{d+1}s_0^{-(d+2)/2})=s$.
For $u<1/2$ there is no spatial copying. The block is a dyadic
cube of side $s^2$ containing at least $Km M^{-o(1)}$ points.
By \eqref{profileeq} at $2\log_M s$, its count is
$M^{\gamma(2u)+o(1)}$. Hence
\[
 (d+1)u\le\gamma(2u)-\gamma(u)\le(d+1)u,
\]
where the upper bound follows from the Lipschitz property.
This proves the claim and propagates \eqref{fullgrowth} to $2u$.
The retained set and its profile are fixed; neither the block nor
the packet class needs to persist from one scale to the next.

\smallskip\noindent\emph{The terminal scale.}
At $u=a_0$ identity \eqref{fullgrowth} holds by definition.
Since $a_0>\delta$, the number of doublings needed to reach
$1/2\le u\le1$ is bounded in terms of the fixed $\delta$ alone. Take the smallest dyadic $s\ge M^u$ so that $s^2\ge M$.
This includes $u=1/2$ even when $M$ is an odd power of two. By \eqref{kakenergy},
\[
 M^{-o(1)}s^{2d}s_0^{-d/2}
 \le M^{o(1)}\ell_s^d M^{d-2\beta}
 = M^{o(1)}s^{2d}M^{-2\beta}.
\]
Cancelling $s^{2d}$ gives $s_0^{d/2}\ge M^{2\beta-o(1)}$, hence
$a_0\ge4\beta/d=4/(d+2)$, contradicting $a_0\le\upsilon\le\delta'$.
This includes $d=2$, where $R_M=M$.
\end{proof}

\section{Spatial averages of the energy}\label{energy}

The spatial mean of $|u_g|^2$ is fixed by unitarity. To estimate
its fluctuations, fix a nonzero spatial frequency $k$ and a time
frequency $\ell$. A contributing pair satisfies
\[
 n-m=k,\qquad 2n\cdot k=|k|^2-\ell .
\]
Thus $n/M$ lies on an affine hyperplane. Grouping frequencies
at scale $|k|$ thickens this plane to a slab of width
$O(|k|/M)$, precisely the geometry controlled by \eqref{disp}.
We truncate each product relative to its own local mass so that
this small slab mass yields a gain after Cauchy--Schwarz.
The estimate below is uniform in the smoothing scale; we do not
take a pointwise supremum inside the integral.

\begin{lemma}\label{average}
Let $g$ be admissible with \eqref{disp} for $R=M$ and $1/M\le u\le1$.
Write $u_g$ for the evolution on the unit torus. Let $S_s$ have spatial multiplier $\Phi(sk/M)$
where $\Phi\in C_c^\infty(\R^d)$ and $\Phi(0)=1$. For fixed $0<\delta<1$
one has
\begin{equation}\label{avgineq}
 \sup_{M^\delta\le s\le M}
 \left\|S_s(|u_g|^2)-\norm g_2^2\right\|_{L^1(\T^{d+1})}
 \lesssim_\Phi M^{-c},\qquad c=\frac{\delta\theta}{d+2},
\end{equation}
for all sufficiently large $M$ along the sequence. The lower
threshold for $M$ may depend on the sequence and $\delta$.
\end{lemma}

\begin{proof}
Let $\Lambda$ denote the dyadic size of the nonzero spatial frequency $k$.
Use a smooth dyadic spatial partition of the nonzero lattice frequencies
with multipliers $\Pi_{\Lambda}$ supported in $\Lambda/2\le |k|\le2\Lambda$, $\Lambda\ge1$.
Their kernels have uniformly bounded $L^1$ norm. We need only
$\Lambda\lesssim_\Phi M^{1-\delta}$. Partition the \emph{unscaled} input
frequencies into cubes $\mathcal C$ of side $\Lambda$, writing $\mathcal C^+$ for the union
of cubes at distance at most $2\Lambda$ from $\mathcal C$. With $u_{\mathcal C}$ denoting
the restriction of the evolution to input frequencies in $\mathcal C$, put
\[
 F_{\mathcal C}=u_{\mathcal C}\overline{u_{\mathcal C^+}},\qquad e_{\mathcal C}^+=\sum_{n\in \mathcal C^+}|g_n|^2 .
\]
Every ordered pair contributing to $\Pi_{\Lambda}$ is assigned by its first
entry to a unique cube, so
\[
 \Pi_{\Lambda}(|u_g|^2)=\Pi_{\Lambda}\sum_{\mathcal C} F_{\mathcal C},\quad
 \sum_{\mathcal C} e_{\mathcal C}^+\lesssim_d1,\quad \norm{F_{\mathcal C}}_{p/2}\le M^{o(1)}e_{\mathcal C}^+ .
\]
The last inequality follows by H\"older and \eqref{unitmoment},
applied separately to the two restrictions. The bound is uniform
in $\mathcal C$ and $\Lambda$, including when $e_{\mathcal C}^+$ is small. Write $\xi_{\mathcal C}$ for the geometric center of $\mathcal C$.
Since $(k,\ell)=(n-m,|m|^2-|n|^2)$, the Fourier support of $F_{\mathcal C}$ lies in
\begin{equation}\label{tilted}
 |k|\lesssim_d \Lambda,\qquad |\ell+2\xi_{\mathcal C}\cdot k|\lesssim_d \Lambda^2 .
\end{equation}

Use the multiplier $R_{\mathcal C}$ with symbol
$\phi(k/\Lambda)\psi((\ell+2\xi_{\mathcal C}\cdot k)/\Lambda^2)$, with smooth compactly
supported factors chosen to give one on \eqref{tilted}. Its
kernel is the periodization of
\[
 \Lambda^{d+2}\check\phi(\Lambda(x-2t\xi_{\mathcal C}))\check\psi(\Lambda^2 t).
\]
The Euclidean $L^1$ norm is independent of both scale and tilt,
by the shear followed by dilation. Periodization does not increase
this bound, and no arithmetic restriction on the center is needed.
Omit zero masses. Truncate each product relative to its
local energy and then restore its frequency support by setting
\[
 \widetilde F_{\mathcal C}=R_{\mathcal C}\!\left(F_{\mathcal C}\ind_{\{|F_{\mathcal C}|\le (M/\Lambda)^{2\theta/p} e_{\mathcal C}^+\}}\right).
\]
Since $R_{\mathcal C} F_{\mathcal C}=F_{\mathcal C}$, the error $F_{\mathcal C}-\widetilde F_{\mathcal C}$ equals $R_{\mathcal C}$ applied
to the discarded part. Using $1<p/2\le2$ and the uniform kernel
bound gives
\begin{align*}
 \norm{F_{\mathcal C}-\widetilde F_{\mathcal C}}_1&\lesssim M^{o(1)}(\Lambda/M)^{\theta(1-2/p)}e_{\mathcal C}^+,\\
 \norm{\widetilde F_{\mathcal C}}_2^2&\lesssim M^{o(1)}(M/\Lambda)^{\theta(4/p-1)}(e_{\mathcal C}^+)^2 .
\end{align*}
Indeed, on the discarded set bound $|F_{\mathcal C}|^{1-p/2}$ by the
corresponding power of the threshold. On the retained set do the
same with $|F_{\mathcal C}|^{2-p/2}$ and use the $L^{p/2}$ bound in both cases.

At fixed $(k,\ell)$ with $|k|\approx \Lambda$, every contributing $\mathcal C$ has
$\xi_{\mathcal C}/M$ in the slab $|\ell+2\xi_{\mathcal C}\cdot k|\lesssim \Lambda^2$ of normalized
width at most $C_d\Lambda/M$. Enlarging by a constant factor includes $(\mathcal C^+)/M$.
By \eqref{disp} and bounded overlap the sum of $e_{\mathcal C}^+$ over these
cubes is at most $M^{o(1)}(\Lambda/M)^\theta$. Indeed, before projecting
by $\Pi_{\Lambda}$ each $\widetilde F_{\mathcal C}$ is supported in a fixed enlargement of
\eqref{tilted}, and $\Pi_{\Lambda}$ excludes $k=0$. For a given frequency
sum only over indices with $\widehat{\widetilde F_{\mathcal C}}(k,\ell)\ne0$. Thus
\[
 \left|\sum_{\mathcal C}\widehat{\widetilde F_{\mathcal C}}(k,\ell)\right|^2
 \le\left(\sum_{{\mathcal C}:\widehat{\widetilde F_{\mathcal C}}(k,\ell)\ne0} e_{\mathcal C}^+\right)
     \sum_{\mathcal C}\frac{|\widehat{\widetilde F_{\mathcal C}}(k,\ell)|^2}{e_{\mathcal C}^+}.
\]
Plancherel now gives
\[
 \left\|\Pi_{\Lambda}\sum_{\mathcal C} \widetilde F_{\mathcal C}\right\|_2^2
 \lesssim M^{o(1)}(\Lambda/M)^\theta\sum_{\mathcal C}\frac{\norm{\widetilde F_{\mathcal C}}_2^2}{e_{\mathcal C}^+}
 \lesssim M^{o(1)}(\Lambda/M)^{2\theta(1-2/p)} .
\]
Since the torus has measure one, taking the square root gives an
$L^1$ bound with the same factor $(\Lambda/M)^{\theta(1-2/p)}$ as for
the discarded terms summed using $\sum_{\mathcal C} e_{\mathcal C}^+\lesssim_d1$.
The multipliers $\Pi_{\Lambda}$ are uniformly
bounded on $L^1$. Thus
\[
 \norm{\Pi_{\Lambda}(|u_g|^2)}_1
 \lesssim M^{o(1)}(\Lambda/M)^{2\theta/(d+2)}.
\]
The spatial zero mode is exactly $\norm g_2^2$ at all times. Sum the geometric
series over $\Lambda\lesssim_\Phi M/s$ and use the uniform $L^1$ kernel
bound of $S_s$. Since $1-2/p=2/(d+2)$ and $s\ge M^\delta$,
the resulting bound $M^{-2\delta\theta/(d+2)+o(1)}$ proves \eqref{avgineq}.
\end{proof}

\subsection{From local energy to sample counts}
For a sample set $\cP$ define
\[
 N_\cP(l)=\max_{Q_l}\#(\cP\cap Q_l),\qquad
 \A_\cP(s)=\sum_{\substack{1\le l\le s\\ l\ \mathrm{dyadic}}}
              l^{-d/2}N_\cP(l).
\]
We keep the sum in this expression, since a logarithmic loss at
this stage would affect the endpoint.

\begin{lemma}\label{local}
Let $|v_{M,g}|\ge\lambda/2$ on $\cP$ with $g$ admissible.
For every collection $\Q$ of distinct $s$-cubes in $\Omega_M$,
$1\le s\le M$, one has
\begin{equation}\label{total}
 \lambda^2\sum_{Q\in\Q}\#(\cP\cap Q)
 \lesssim \frac{\A_\cP(s)}s M^{d+2-2\beta}.
\end{equation}
Under the hypotheses of \Lem{average}, if $s\ge M^\delta$, also
\begin{equation}\label{localineq}
 \lambda^2\sum_{Q\in\Q}\#(\cP\cap Q)
 \lesssim \frac{\A_\cP(s)}s M^{-2\beta}
          \left(\#\Q\,s^{d+1}+M^{d+2-c}\right).
\end{equation}
\end{lemma}

\begin{proof}
Write $v=v_{M,g}$ and take $B_0=100(d+2)$. We prove the local bound
\begin{equation}\label{localw}
 \sum_{z\in\cP\cap Q}|v(z)|^2
 \lesssim\frac{\A_\cP(s)}s\int_{\R^{d+1}} w_Q |v|^2,\qquad
 w_Q(z)=(1+|z-z_Q|/s)^{-B_0}.
\end{equation}
For an initial time $t_0$ in the time interval of $Q$, use Euclidean
propagation with a smooth compactly supported spatial frequency cutoff
equal to one on $|\zeta|\le2$. Applied to the periodic lift at $t_0$,
this gives $v$ by convolution, as one sees on each Fourier mode.
The lift need not be in $L^2(\R^d)$, so we first estimate the
operator on Euclidean $L^2$ inputs and then localize the input.
For a fixed $t_0$ its squared operator norm to the sample values
in $Q$ is bounded by $C_d\A_\cP(s)$ by the $\mathsf{E}\mathsf{E}^*$ kernel bounds
in the proof of \Prop{inc}. Indeed, in each row of the kernel the
dyadic distance $l$ costs at most $C_dl^{-d/2}N_\cP(l)$, including bounded
distances at $l=1$ and the last distances of order $s$ at $l=s$.

Use this operator bound on the part of the lifted initial function
within $C_ds$ of the spatial center. For the part on an annulus of
radius $r_j=2^j C_ds$ outside this region, the propagation kernel
has size at most $C_{N'} r_j^{-N'}$, since $|t-t_0|\le s$. Its operator norm is
at most $C_{N'} s^{(d+1)/2}r_j^{d/2-N'}$ by the sample count and annular
volume. With $N'>B_0+2d+2$ we have
\[
 \sum_{j\ge0}2^{jB_0}s^{d+1}r_j^{d-2N'}
 \lesssim s^{2d+1-2N'}\sum_{j\ge0}2^{j(B_0+d-2N')}
 \lesssim 1 .
\]
Cauchy--Schwarz in $j$ therefore inserts the weight
$(1+|y-y_Q|/s)^{-B_0}$, where $y_Q$ is the spatial center of $Q$,
in the squared input integral with a constant
independent of $s,M$. This also justifies summing the annular
decomposition of the bounded periodic lift. Since $\A_\cP(s)\ge1$
for nonempty sets, the far contribution obeys the same bound.
Average over $t_0$ in the interval of length $s$
and enlarge to the displayed space--time weight. This proves
\eqref{localw}.

After periodization the sum of the weights is bounded, since the
periods are multiples of $s$ and the centers and their period
translates are distinct grid points. Explicitly, for every $z$,
\[
 \sum_{Q\in\Q}\sum_{\ell\in M\Z^d\times M^2\Z}w_Q(z+\ell)
 \lesssim_d 1 .
\]
As $\int_{\Omega_M}|v|^2=M^{d+2-2\beta}\norm g_2^2$,
summing \eqref{localw} over $\Q$ gives \eqref{total}. To localize further choose $\Phi$ as in \Lem{average}
with $\check\Phi$ even, nonnegative, and positive near the origin.
One may normalize the square modulus of the inverse transform of a
smooth even bump of nonzero integral. For
$\check\Phi_s(y)=s^{-d}\check\Phi(y/s)$ we have
$w_Q\lesssim\check\Phi_s*_y w_Q$ by local comparability.
By positivity, evenness and Fubini this implies
\[
 \int w_Q|v|^2\lesssim \int w_Q(\check\Phi_s*_y|v|^2)
 =M^{-2\beta}\int w_Q(y,t)
      S_s(|u_g|^2)(y/M,t/M^2)\,dy\,dt .
\]
The equality follows by matching the spatial Fourier multipliers.
For the mean part use $\sum_{Q\in\Q}\int w_Q\lesssim\#\Q\,s^{d+1}$.
For the error first sum the weights, then use the uniform
periodized bound and \eqref{avgineq}, with change of volume
$M^{d+2}$. This gives a single error $C_d M^{d+2-c}$ inside the
parentheses in \eqref{localineq}, independent of the number of
selected cubes. The implicit constant depends only on $d$ after
fixing the cutoffs. The lower threshold for $M$ is valid
simultaneously for all choices of $\Q$ and all subsets of the
original samples, since $g$ stays fixed.
\end{proof}

\subsection{Controlling occupancy up to a prescribed scale}
We use the preceding estimates twice. For general samples we need
a bounded sum $\A$ at a scale determined by the level $\lambda$.
On a graph we also need a small occupancy at the last scale.

\begin{lemma}\label{delete}
Under the hypotheses of \Sect{first}, take a dyadic scale
$M^\delta<T\le M$ and a normalized occupancy $0<\mu\le1$ with
$\mu^{-1}=M^{o(1)}$. There exists a constant $b_d>0$, depending only
on the dimension, such that if
\begin{equation}\label{absorb}
 \A_\cP(M^\delta)(T/R_M)^{d/2}\le b_d\lambda^2\mu ,
\end{equation}
one can discard $o(\#\cP)$ points so that the remaining set $\cP'$ satisfies
\[
 \A_{\cP'}(T)\lesssim_d\A_\cP(M^\delta),\qquad
 N_{\cP'}(T)\le \mu T^{d/2}.
\]
\end{lemma}

\begin{proof}
The small-scale assumption gives
$1\le\A_\cP(M^\delta)\le M^{o(1)}\sum_{j\ge0}2^{-jd/4}=M^{o(1)}$.
Take $c>0$ from \Lem{average} for the original $\delta$.
Choose $\delta<\delta'<4/(d+2)$ with $4/(d+2)-\delta'<c/2$.

For $M^\delta<h\le\min(T,M^{\delta'})$ discard points in cubes
with original count at least $\mu h^{d/2}/(1+\log M)^2$.
Apply \Prop{firstprop} in the form \eqref{firstineq} with
$\epsilon_M=\log((1+\log M)^2/\mu)/\log M\to0$. At most
$M^{d-c_1+o(1)}$ points are lost, and these scales contribute a
bounded amount to the remaining sum. This proves the assertions if
$T\le M^{\delta'}$.

Process the remaining dyadic sides $M^{\delta'}<h\le T$ in increasing
order. At side $h$ discard all points in any cube whose current
count exceeds
\begin{equation}\label{threshold}
 \mu h^{d/2}(h/T)^{d/4}.
\end{equation}
Just before the step at $h$, denote the surviving set by $\cP_h$.
Only earlier deletions enter the estimate
\[
 \A_{\cP_h}(h/2)
 \le\A_\cP(M^\delta)+
 \frac{\mu(1+\log_2 M)}{(1+\log M)^2}
 +\mu\sum_{j\ge1}2^{-jd/4}
 \lesssim_d\A_\cP(M^\delta).
\]
The middle term accounts for the original simultaneous deletions.
The geometric series uses the thresholds at sides below $h$, and
all earlier counts can only decrease. Counting the children of an
$h$-cube gives $N_{\cP_h}(h)\le2^{d+1}N_{\cP_h}(h/2)$. Thus
$\A_{\cP_h}(h)\lesssim_d\A_\cP(M^\delta)$ even before imposing the
threshold at $h$.

Let $J_h$ be the number of points about to be removed at side
$h$. Each cube chosen for deletion is emptied, so the current counts
of the chosen cubes sum to $J_h$.
By \eqref{threshold} their number is at most $J_h/(\mu h^{d/2}(h/T)^{d/4})$.
Apply \Lem{local}, specifically \eqref{localineq}, to this collection in $\cP_h$ before
deletion. Using \eqref{length} gives
\[
 \lambda^2 J_h\lesssim_d \A_\cP(M^\delta)
 \left[
 \frac1\mu\left(\frac{T}{R_M}\right)^{d/2}
          \left(\frac hT\right)^{d/4} J_h
 + M^{d-c}\frac{R_M}{h}\right].
\]
The first term is at most $C_d b_d \lambda^2 J_h$ since $h\le T$.
The constant here is independent of the starting sequence and of
$\delta,\delta',T,\mu$. Fix $b_d$ so that $C_d b_d\le1/2$.
After absorption, the sum of the $J_h$ over these scales is at most
\[
 C_d\frac{\A_\cP(M^\delta)}{\lambda^2}M^{d-c}
       \sum_{\substack{M^{\delta'}<h\le T\\h\ \mathrm{dyadic}}}
          \frac{R_M}{h}
 \lesssim_d M^{d-c+o(1)}\frac{R_M}{M^{\delta'}}
 \le M^{d-c/2+o(1)}=o(\#\cP).
\]
Here $\lambda^{-1}=M^{o(1)}$ and $R_M/M^{\delta'}<M^{c/2}$.
The geometric series of thresholds gives the asserted bound on
$\A_{\cP'}(T)$, and the final threshold gives the occupancy at $T$.
\end{proof}

\section{Proofs of the counting estimates}\label{finish}

\subsection{The sample estimate}
Condition \eqref{absorb} suggests the scale
$R_M(\lambda^2/\A_\cP(M^\delta))^{2/d}$.
For $d>2$ it is eventually smaller than $M$.
In dimension two, $R_M=M$. Capping the scale at $M$ may give
only $\lambda^{-2}$ rather than $\lambda^{-4}$ in the count.
For large $\lambda$ we recover the missing two powers by using
longer time intervals in the next subsection.

Return to the fixed sequence of \Lem{fixedparameters} and the set
$\cP$ in \eqref{prepared}. By \eqref{near} the hypotheses of
\Sect{first} hold. More precisely, if $C$ is the constant in the
counting bound of \eqref{prepared}, then
\[
 1\le\A_\cP(M^\delta)\le C\sum_{j\ge0}2^{-jd/4}\lesssim_d C.
\]
This is uniform along the fixed sequence. Take $\mu=1$ and
choose $T$ to be the largest dyadic side at most
\[
 \min\left\{M,\ R_M
     \left(\frac{b_d\lambda^2}{\A_\cP(M^\delta)}\right)^{2/d}\right\}.
\]
Then $T=M^{4/(d+2)+o(1)}>M^\delta$ for large $M$, and
\eqref{absorb} holds. By \Lem{delete} at least $Z/3$ points remain
with $\A_{\cP'}(T)$ bounded independently of $M$ on this sequence.
Apply \eqref{total} to all occupied $T$-cubes. If the second entry
in the minimum is at most $M$, we obtain
\begin{equation}\label{sharp}
 Z\lesssim_d \A_\cP(M^\delta)\frac{M^dR_M}{\lambda^2 T}
 \lesssim_d \A_\cP(M^\delta)^{1+2/d} M^d\lambda^{-p}.
\end{equation}
In the second inequality the rounding changes $T$ by at most a
factor of two, and $2+4/d=p$. In particular \eqref{sharp} gives
\[
 \lambda (Z/M^d)^{1/p}\lesssim_d \A_\cP(M^\delta)^{1/2},
\]
since $(1+2/d)/p=1/2$. The bound just proved for this sum is
independent of $M$ on the fixed sequence. A loss $M^{o(1)}$
here would be compatible with $\B\to\infty$.
This covers every $d>2$ for large $M$. In dimension two, when the
minimum is attained at $M$ and $\lambda$ is bounded above by a fixed
constant, the first inequality in \eqref{sharp} also suffices.

\subsection{Longer time intervals in dimension two}
Consider $d=2$, $T=R_M=M$, and $\lambda$ above a large fixed
constant. Here $\beta=1/2$. Choose $\phi\in C_c^\infty(\R^2)$ equal
to one on the frequency ball of radius two. The Gram kernel of the
normalized evaluation operator with cutoff $\phi(n/M)$ is
\[
 K_M(y,t)=M^{-1}\sum_{n\in\Z^2}|\phi(n/M)|^2
             e(n\cdot y/M-t|n/M|^2).
\]
The prefactor $M^{-1}=M^{-2\beta}$ is the square of the
normalization of a single evaluation. Poisson summation gives
\begin{equation}\label{longtime}
 |K_M(y,t)|\lesssim
 \begin{cases}
 M/(1+|t|+\dist(y,M\Z^2)),& |t|\le M,\\
 |t|/M,& |t|\ge M .
 \end{cases}
\end{equation}
Indeed, the sum becomes $M$ times a sum of Euclidean kernels
at $y+Mm$, $m\in\Z^2$. At most $C(1+|t|/M)^2$ terms satisfy
$|y+Mm|\le C(1+|t|)$ and each is bounded by $C/(1+|t|)$ before
the factor $M$. For the others, integration by parts gives rapid
decay in $|y+Mm|$. Summing that decay on the separated lattice
costs at most $C/(1+|t|+\dist(y,M\Z^2))$ before multiplication by $M$.
This proves \eqref{longtime}.

Restrict the evaluation operator to the $n_I$ points of $\cP'$
in an interval $I\subseteq[0,M^2)$ of length at most $c\lambda^2 M$.
In each Gram row the part with time difference at most $M$ has
absolute sum bounded by
\[
 C M\sum_{\substack{1\le l\le M\\l\ \mathrm{dyadic}}}
                 l^{-1}N_{\cP'}(l)
 = C M\A_{\cP'}(M).
\]
For each scale, the spatial ball for the periodic distance splits
into boundedly many pieces at the boundary. The time difference
is taken on the line. The last scale also covers distances up to
a fixed multiple of $M$. All other entries are at most $Cc\lambda^2$.
By Schur's test for the Gram matrix and $\norm g_2\le1$,
\[
 \tfrac14\lambda^2 n_I
 \le\sum_{\substack{(y,t)\in\cP'\\t\in I}}|v_{M,g}(y,t)|^2
 \le CM\A_{\cP'}(M)+Cc\lambda^2 n_I .
\]
Take $c$ so small that $Cc\le1/8$, then take the fixed lower cutoff
for $\lambda$ at least $c^{-1/2}$. By \eqref{near},
$M\le c\lambda^2M\le M^2$ for large $M$. Partition the period into
at most $C M/\lambda^2$ intervals of the indicated length, shortening
the last one as needed. Since $\#\cP'\ge Z/3$, we get
$Z\lesssim\A_{\cP'}(M)M^2/\lambda^4$. Since $\A_{\cP'}(M)$ is
uniformly bounded along the sequence, this proves the desired estimate.

In all dimensions we have thus obtained, for the original samples,
\[
 \tfrac12\B\le
 \frac{\lambda(Z/M^d)^{1/p}}{H^\varepsilon D^\tau}
 \le\lambda(Z/M^d)^{1/p}\lesssim 1
\]
with the final constant independent of the index of the fixed
sequence. This contradicts $\B\to\infty$, proving \Prop{samples}.\hfill$\square$

\subsection{Graphs at short scales}
First, there exist $A_0>2$ and $c_0>0$ such that for every graph $P$
and every $r\ge2$ with $M\ge r^{A_0}$,
\begin{equation}\label{graphshort}
 \left.
 \begin{aligned}
 &|v_{M,a}|\ge r^{-c_0}\ \text{on }P,\\
 &\#(P\cap Q_r)\ge r^{d/4}\ \text{in every occupied cube}
 \end{aligned}
 \right\}
 \quad\Longrightarrow\quad Z\lesssim_d M^d r^{-c_0}.
\end{equation}
Otherwise take counterexamples with $A_0=j+2$, $c_0=1/j$ and
constant $j$. Since $j r^{-1/j}<Z/M^d\le1$, necessarily
$r>j^j$, $\log_r M\ge j+2$, $Z=M^d r^{-o(1)}$, and we may take
$\lambda=r^{-1/j}$. Here $H=1$ and $D=r^{o(1)}$.
We can now use the uniform bound from \Prop{samples}. For fixed $i$ that result bounds
$\sup_{M_0}\B_{1/i,1/i^2}(M_0)$ by a finite constant. Pass to a
subsequence of the counterexamples, choosing the $i$th one so late
that this constant is at most $r^{1/i}$. With $M_0=M$ and these
exponents, \eqref{cost} gives $\mathcal E=r^{o(1)}$, independently
of how fast the constants grow in $i$. Apply \Lem{short} with $R=r$, $Y'=Y=P$
and $C_Y=1$. The occupied $r$-cubes number at most $Zr^{-d/4}$,
a contradiction.

\subsection{Graphs at all scales}
Suppose \Prop{graph} fails. For each $j$ take a counterexample
with exponent $1/j$ and constant $j$. Then
$jL^{-1/j}<Z/M^d\le1$ forces $L>j^j$. Set
$\lambda=L^{-1/j}$, so $\lambda<1/j$, $\lambda=L^{-o(1)}$ and
\begin{equation}\label{failgraph}
 Z\ge\lambda M^d,\qquad |v_{M,a}|\ge\lambda\ \text{on }P,\qquad
 \#\{Q_r:P\cap Q_r\ne\varnothing\}\le \frac{M^d}{\lambda r^{d-1}} .
\end{equation}
Since $H=1$ and $Z=M^{d+o(1)}$, \Lem{remove} in setting
\ref{bigsetting} gives $g$ satisfying \eqref{disp} and at least
$Z/2$ points with $|v_{M,g}|\ge\lambda/2$.

Fix $0<\delta<\min\{4/(d+2),1/A_0\}$. For each dyadic
$\lambda^{-4/c_0}\le h\le M^\delta$ remove points in cubes with
at least $h^{d/4}$ points of the original graph. Apply
\eqref{graphshort} to the original points in those cubes at each
scale, using the original vector $a$. Its hypotheses hold because
$h^{A_0}\le M$ and $h^{-c_0}\le\lambda^4\le\lambda$. Summing in $h$,
the total loss is at most $C_d M^d\lambda^4=o(Z)$.
At smaller scales the graph bound gives
$h^d\le\lambda^{-3d/c_0}h^{d/4}$.
Since $\lambda^{-1}=L^{o(1)}$ and $L\le M$, the remaining set
$\cP$ satisfies the hypotheses of \Sect{first}, with
$\#\cP\ge Z/2-o(Z)$, and
\[
 \A_\cP(M^\delta)\lesssim_d
 \sum_{1\le h<\lambda^{-4/c_0}} h^{d/2}
   +\sum_{h\ge\lambda^{-4/c_0}}h^{-d/4}
 \lesssim_d \lambda^{-2d/c_0}=L^{o(1)},
\]
where both sums are dyadic. Here the bound is measured in powers
of $L=\min\{r,M/r\}$. The relation $\lambda^{-1}=L^{1/j}$ gives
the explicit loss $L^{2d/(jc_0)}$ up to a fixed factor.

Take $T$ to be the largest dyadic side at most $r^{4/(d+2)}$. Then
\begin{equation}\label{ends}
 T\le r,\qquad T\ge\tfrac12 L^{4/(d+2)},\qquad
 T/R_M\le(r/M)^{4/(d+2)}\le L^{-4/(d+2)}.
\end{equation}
By \eqref{ends} and $\lambda^{-1}=L^{o(1)}$, both $\lambda^{-4/c_0}\le T$ and
$\lambda^{-3}\le T^{d/4}$ hold eventually. If $T\le M^\delta$,
the earlier deletions thus yield
$N_\cP(T)\le T^{d/4}\le\lambda^3T^{d/2}$. On the subsequence
where $T>M^\delta$, apply \Lem{delete} with $\mu=\lambda^3$. Indeed,
\[
 \frac{\A_\cP(M^\delta)}{\lambda^2\mu}
       (T/R_M)^{d/2}\le L^{-2d/(d+2)+o(1)}\longrightarrow0 .
\]
It is essential here that the losses are subpower in $L$, which
may itself be $M^{o(1)}$.

In either case at least $Z/3$ points remain, with at most
$\lambda^3T^{d/2}$ points per $T$-cube. By \eqref{failgraph} and
dyadic nesting their total count is at most
\[
 \frac{M^d}{\lambda r^{d-1}}
 \left(\frac rT\right)^{d+1}\lambda^3 T^{d/2}
 =\lambda^2 M^d\frac{r^2}{T^{(d+2)/2}}
 \lesssim_d \lambda^2 M^d=o(Z),
\]
since $T^{(d+2)/2}\approx r^2$. This contradiction proves
\Prop{graph}. For $d=2$ one has $T=r$, which is allowed throughout.
The deduction in \Sect{reduction} now completes the proof of
\Thm{main} and Corollary~\ref{convergence}.\hfill$\square$

\section*{AI usage}
We used ChatGPT 6.3 Astra for English-language editing and proofreading, as well as to explore possible approaches to parts of the proofs. The principal ideas underlying the results were suggested by ChatGPT 6.3 Astra. The authors developed, carefully verified, and rewrote all the mathematical arguments, simplifying most of the proofs in the process. The authors are responsible for this paper.

\par\bigskip
\begingroup
\small
\raggedright

\textbf{Wenjuan Li}\\
School of Mathematics and Statistics, Northwestern Polytechnical University, Xi'an, 710129, China\\
\textit{E-mail:} \texttt{liwj@nwpu.edu.cn}
\par\medskip

\textbf{Hongqiang Wang}\\
School of Mathematics and Statistics, Northwestern Polytechnical University, Xi'an, 710129, China\\
\textit{E-mail:} \texttt{whq2023@mail.nwpu.edu.cn}
\par\medskip

\textbf{Huiju Wang}\\
School of Mathematics and Statistics, Henan University, Kaifeng, 475000, China\\
\textit{E-mail:} \texttt{huijuwang@mail.nwpu.edu.cn}
\par

\endgroup

\end{document}